\documentclass[11pt]{article}
\usepackage[bookmarks=false, backref=page]{hyperref}
\usepackage[left=2.00cm, right=2.00cm, top=2.50cm, bottom=2.50cm]{geometry}
\usepackage{setspace}
\usepackage{abstract}
\usepackage{cite}
\usepackage{amsthm}
\usepackage{amsmath}
\usepackage{amsfonts}
\usepackage{amssymb}
\usepackage{mathrsfs}
\usepackage{color}
\usepackage{graphicx}
\usepackage{multirow}
\usepackage{booktabs}
\usepackage{indentfirst}
\usepackage{extarrows}
\usepackage{arydshln}
\usepackage{hyperref}
\usepackage{comment}
\usepackage{bbm}
\allowdisplaybreaks[4]
\numberwithin{equation}{section}
\usepackage{authblk}
\makeatletter

\newcommand{\Rmnum}[1]{\expandafter\@slowromancap\romannumeral #1@}
\makeatother

\newtheorem*{conjecture}{Conjecture}
\newtheorem{theorem}{Theorem}[section]

\newtheorem{lemma}[theorem]{Lemma}

\newtheorem{proposition}[theorem]{Proposition}

     \newcommand{\BF}{{\mathbb {F}}}

     \newcommand{\BP}{{\mathbb {P}}}
    \newcommand{\BQ}{{\mathbb {Q}}} \newcommand{\BR}{{\mathbb {R}}}

\newcommand{\sgn}{{\mathrm{sgn}}}
\newcommand{\lcm}{{\mathrm{lcm}}}
\newcommand{\Gal}{{\mathrm{Gal}}}

    \DeclareFontFamily{U}{wncy}{}
\DeclareFontShape{U}{wncy}{m}{n}{<->wncyr10}{}
\DeclareSymbolFont{mcy}{U}{wncy}{m}{n}
\DeclareMathSymbol{\Sha}{\mathord}{mcy}{"58}

\author{Tong Wei and Shuai Zhai}
\title{Mixed moment of quadratic twists of modular $L$-functions}

\begin{document}
\date{}
\maketitle

\begin{abstract}
Let $f$ and $g$ be distinct newforms. We obtain an upper bound for the mixed first moment of quadratic twists of their $L$-functions, and improve the error term in Li's asymptotic formula for the second moment to $O(X)$. When $f$ and $g$ correspond to two non-isogenous elliptic curves over $\mathbb{Q}$, we use divisibility properties of modular symbols to establish a lower bound for the mixed first moment under Goldfeld's conjecture and a stronger one under Sarnak's conjecture.
\end{abstract}
\section{Introduction}

Let $f$ and $g$ be distinct normalized holomorphic cuspidal Hecke newforms with trivial central character, odd levels $q_1$ and $q_2$, even weights $\kappa_1$ and $\kappa_2$, and complex $L$-series $L(s, f)$ and $L(s, g)$, respectively. For any fundamental discriminant $D$, let $\chi_D(\cdot)=\left(\frac{D}{\cdot}\right)$ denote the primitive quadratic character of conductor $|D|$, and write $f \otimes\chi_D$ and $g \otimes\chi_D$ for the quadratic twist of $f$ and $g$ by $\chi_D$, respectively. In this paper, we study the mixed moment
\begin{equation}\label{eq.1.1}
\sideset{}{^*}\sum_{d} L\left(\tfrac{1}{2},f\otimes\chi_{8d}\right) L\left(\tfrac{1}{2},g\otimes\chi_{8d}\right),
\end{equation}
where $\sum^{*}$ denotes a sum over square free integers. For convenience, we restrict ourselves to fundamental discriminants of the form $8d$, where $d$ is odd and square free. Other fundamental discriminants can be treated similarly, with suitable modifications at the prime $2$.

As pointed out by Heap--Li \cite{Heap}, the evaluation of such mixed moments is closely related to the problem of simultaneous non-vanishing of quadratic twists of cusp forms. An asymptotic formula for \eqref{eq.1.1} remains out of reach in general. In this paper, we establish an unconditional upper bound for \eqref{eq.1.1} and obtain several conditional lower bounds in the case of elliptic curves. Let $J(x): (0, \infty)\rightarrow\mathbb{R}_{>0}$ be a smooth function compactly supported in $[1/2, 2]$, not identically zero. Our first main result is the following upper bound.

\begin{theorem}\label{main-thm}
We have
\begin{equation*}
\sideset{}{^*}\sum_d L\left(\tfrac{1}{2}, f\otimes\chi_{8d}\right)
L\left(\tfrac{1}{2}, g\otimes\chi_{8d}\right)J\left(\tfrac{8d}{X}\right)\ll X,
\end{equation*}
where the implied constant depends on $J$, $f$ and $g$.
\end{theorem}

We also improve the error term in Li \cite{Li} to $O(X)$. Assuming that either the root number $w_f$ of $f$ is $+1$ or the level of $f$ is not a square, we obtain our second main result.

\begin{theorem}\label{second-thm}
For any normalized primitive form $f$ with odd level $q$ and weight $\kappa$, we have
\begin{equation*}
\sideset{}{^*}\sum_{(d, 2q)=1 } L\left(\tfrac{1}{2}, f\otimes\chi_{8d}\right)^2 J\left(\tfrac{8d}{X}\right)=\frac{X\log X}{\pi^2\zeta(2)}\widetilde{J}(1)L(1, \operatorname{sym}^2 f)^3 
(Z_1^*\left(\tfrac{1}{2}, \tfrac{1}{2}; 1\right)+w_f Z_1^*\left(\tfrac{1}{2}, \tfrac{1}{2}; q\right))+O(X),
\end{equation*}
where the implied constant in the $O$-term depends on $J$, $f$. Here, $\widetilde{J}(\omega)=\int_{0}^{+\infty}J(x)x^{\omega-1}dx$ is the Mellin transform of $J$, the $Z_1^*\left(1/2, 1/2; Q \right)$ is defined as in \eqref{eq.z_q'}.
\end{theorem}
In contrast to Li's approach, we start with a dyadic partition and decompose the sum into four parts. Each part is truncated by the form $a\le Y$, where the truncation parameter $Y$ will be chosen later depending on the decomposition. We apply Poisson summation to the form $a\le Y$ to separate the diagonal and off-diagonal contributions, where the diagonal contribution continues to yield the main term. For the off-diagonal contribution and the form $a>Y$, we apply Li's large sieve inequality \eqref{eq.2.1}. By choosing a suitable parameter $Y$, the contributions from the off-diagonal part and the form $a>Y$ yield a saving of $(\log\log X)^4$.

Following Li's breakthrough \cite{Li} on the second moment of quadratic twists of modular $L$-functions, Kumar--Mallesham--Sharma--Singh \cite{KMSS} and Jiang--Shen--Tang \cite{JST} established asymptotic formulae for the corresponding second moment of central derivatives. Zhou \cite{Zh} and Huang \cite{H} studied analogues of \eqref{eq.1.1} involving first derivatives. We remark that the methods used to prove Theorem \ref{main-thm} and  Theorem \ref{second-thm} can also be applied to improve the error terms in all of the above results.

If $f$ and $g$  are modular forms attached to non-isogenous elliptic curves $E_1$ and $E_2$, respectively. Let $w(E)$ denote the root number of the elliptic curve $E$. For each discriminant $d$ of a quadratic extension of $\BQ$, we write $E^{(d)}$ for the twist of $E$ by this quadratic extension. As usual, we have the following Taylor expansion of $L(s, E^{(d)})$ at $s=1$ with the form
\begin{equation}\label{Taylor2}
L(s, E^{(d)})=\sum_{i=r}^{\infty} c_i (s-1)^i=c_{r}(s-1)^{r}+c_{r+1}(s-1)^{r+1} + \cdots,
\end{equation}
where $c_{r}\neq 0$ and $r$ is the analytic rank of $E^{(d)}$. We now turn to lower bounds for \eqref{eq.1.1} under two different hypotheses. We begin by recalling the following conjecture of Goldfeld \cite{Goldfeld} in 1979.
\begin{conjecture}[Goldfeld]
Let $E$ be an elliptic curve defined over $\BQ$. For each
non-negative integer $r$, put
$$
N_r(X):=\#\left\{0<|d|\leq X: d \text{ square free},\,
\operatorname{ord}_{s=1}L(s, E^{(d)})=r\right\}.
$$
Then, for $r=0,1$, we have
$$
N_r(X)\sim\frac{1}{2}
\#\{0<|d|\leq X: d \text{ square free}\}
$$
as $X\to\infty$. In particular, we have 
$$
N_{\geq 2}(X):=\sum_{r\geq 2}N_r(X)=o(X).
$$
\end{conjecture}

\begin{theorem}\label{Fourth-thm}
Let $E_1$ and $E_2$ be non-isogenous elliptic curves over $\BQ$ with conductors $q_1, q_2$, respectively. Suppose that there exists a positive square free integer $d_0$ such that both $E_1^{(d_0)}$ and $E_2^{(d_0)}$ have root number $+1$. Assume that Goldfeld's conjecture holds for both $E_1$ and $E_2$. Then
\begin{equation*}
\sideset{}{^*}\sum_{X<d\leq 2X} L(1,E_1^{(d)})L(1,E_2^{(d)}) \gg (\log X)^{\frac{2}{5}},
\end{equation*}
where the implied constant depends only on $E_1$ and $E_2$. 
\end{theorem}
Recently, Diaconu \cite{Diaconu} showed that, assuming the rank zero part of Goldfeld's conjecture for both $E_1$ and $E_2$, the central values $L(1,E_1^{(d)})$ and $L(1,E_2^{(d)})$ are simultaneously nonzero for almost all square-free integers $d$ satisfying $w(E_1^{(d)})=w(E_2^{(d)})=1$, provided that at least one such $d$ exists. Our main interest here lies in obtaining a quantitative lower bound for the mixed moment. In this paper, we apply the divisibility properties of modular symbols established by Zhai \cite{Zhai}.

A more precise prediction for the frequency of quadratic twists of positive even analytic rank is due to Sarnak.

\begin{conjecture}[Sarnak]
With the notation of Goldfeld's conjecture, we have
$$
N_{\geq 2,\mathrm{even}}(X):=\sum_{j\geq 1}N_{2j}(X)=X^{\frac{3}{4}+o(1)},
$$
as $X\to\infty$.
\end{conjecture}

This conjecture is attributed to Sarnak by Conrey--Keating--Rubinstein--Snaith \cite{Conrey} and is stated explicitly by Watkins\cite{Wat08}. Based on random matrix theory, Conrey et al. \cite{Conrey} proposed a refinement of this conjecture of the form
$$
N_{\geq 2,\mathrm{even}}(X)
\sim c_E X^{\frac{3}{4}}(\log X)^{b_E},
$$
where $c_E$ and $b_E$ are constants depending on $E$. Under Sarnak's conjecture, we obtain a stronger lower bound for the mixed moment.

\begin{theorem}\label{Third-thm}
Let $E_1$ and $E_2$ be non-isogenous elliptic curves over $\BQ$ with conductors $q_1$ and $q_2$, respectively. Suppose that there exists a positive square-free integer $d_0$ such that both $E_1^{(d_0)}$ and $E_2^{(d_0)}$ have root number $+1$. Assume that Sarnak's conjecture holds for $E_1$ or $E_2$. Then
$$
\sideset{}{^*}\sum_{X<d\leq 2X} L(1,E_1^{(d)})L(1,E_2^{(d)}) \gg X^{\frac{1}{2}}(\log X)^{\frac{1}{5}},
$$
where the implied constant depends only on $E_1$ and $E_2$.
\end{theorem}

We remark that, in fact, the proof of Theorem \ref{Third-thm} only requires the weaker assumption that
$$
N_{\geq 2,\mathrm{even}}(X)
=o\left(\frac{X}{\log X}\right)
$$
for at least one of the two elliptic curves.

The hypothesis on the root numbers in Theorems \ref{Fourth-thm} and \ref{Third-thm} cannot be omitted in general. Indeed, consider the two non-isogenous elliptic curves
$$
\begin{aligned}
E_1 &: y^2+xy+y=x^3-x^2-279x-906,\\
E_2 &: y^2+y=x^3+x^2-12x-17,
\end{aligned}
$$
with conductors $7^2\cdot 13^2$ and $37^2$, respectively. A straightforward calculation of the local root numbers shows that
$$
w(E_1^{(d)})=-\operatorname{sgn}(d), \ \
w(E_2^{(d)})=\operatorname{sgn}(d)
$$
for every nonzero square free integer $d$. Hence, we always have
$$
L(1,E_1^{(d)})L(1,E_2^{(d)})=0
$$
for all such $d$.

\medskip

{\bf Acknowledgements}. The authors would like to thank Dorian Goldfeld, Yongxiao Lin and Quanli Shen for their helpful discussions, and Xiannan Li for sharing insightful ideas and arguments concerning the lower bounds.

\section{Preliminary results}

Let $f$ be a normalized primitive Hecke eigenform of weight $\kappa$ for the congruence subgroup $\Gamma_0(q)$. It has Fourier expansion
\begin{equation*}
f(z)=\sum_{n=1}^{\infty}\lambda_{f}(n)n^{\frac{\kappa-1}{2}}e(nz)\in S_{\kappa}(\Gamma_0(q)),
\end{equation*}
and satisfies $\lambda_f(1)=1$ and $|\lambda_f(n)|\leq\tau(n)$ for all $n\geq1$, where $\tau(n)$ is the divisor function.
The $L$-function associated with $f$ is given by
\begin{equation*}
L\left(s, f\right)=\sum_{n=1}^{\infty}\frac{\lambda_f(n)}{n^s}=\prod_{p\nmid q}\left(1-\frac{\lambda_f(p)}{p^s}+\frac{1}{p^{2s}}\right)^{-1}
\prod_{p\mid q}\left(1-\frac{\lambda_f(p)}{p^s}\right)^{-1}
\end{equation*}
for $\Re(s)>1$. We study the family of twists of $f$ by quadratic characters. For $d$ a fundamental discriminant coprime to $q$, let $\chi_d(\cdot)=\left(\frac{d}{\cdot}\right)$ denote the primitive quadratic character with conductor $\lvert d\rvert$. Then $f\otimes\chi_d$ is a primitive Hecke eigenform of level $q\lvert d\rvert^{2}$ and the twisted $L$-function is defined  by
\begin{equation*}
L(s, f \otimes \chi_d)=\sum_{n=1}^{\infty}\frac{\lambda_f(n)\chi_d(n)}{n^s}=\prod_{p\nmid qd}\left(1-\frac{\lambda_f(p)\chi_{d}(p)}{p^s}+\frac{1}{p^{2s}}\right)^{-1}
\prod_{p\mid q}\left(1-\frac{\lambda_f(p)\chi_{d}(p)}{p^s}\right)^{-1},
\end{equation*}
for $\Re(s)>1$. The completed $L$-function is
\begin{equation}
\Lambda\left(s, f \otimes \chi_d\right)=\left(\frac{\sqrt{q}\lvert d\rvert}{2 \pi}\right)^s \Gamma\left(s+\frac{\kappa-1}{2}\right) L(s, f \otimes \chi_d).
\end{equation}
It has the functional equation
\begin{equation}
\Lambda\left(s, f \otimes \chi_d\right)=w_f\chi_d(-q)\Lambda\left(1-s, f \otimes \chi_d\right),
\end{equation}
where $w_f$ is the sign of the functional equation of $L(s, f)$ (or the root number of the elliptic curve $E$ associated to $f$). Note that $\chi_d(-1)=\pm1$ depending on whether $d$ is positive or negative, and if $w_f\chi_d(-q)=-1$, then $L(1/2, f\otimes \chi_d)=0$.

If $f$ is a modular form attached to elliptic curve $E$ with conductor $q$.
Define $\Omega_E^+$ (resp. $i\Omega_E^-$) to be the least positive real (resp. purely imaginary) period of a N\'{e}ron differential of a global minimal equation for $E$, and $\Omega_f^+$ (resp. $i\Omega_f^-$) to be the least positive real (resp. purely imaginary) period of $f$, where $\Omega_E^\pm$ and $\Omega_f^\pm$ are all real. Let $\nu_E$ be the Manin constant of $E$. Thus, we have $\Omega_E^\pm = \nu_E \Omega_f^\pm$. We also define $\Omega_f := \Omega_E/\nu_E$, which is equal to $\delta_{E}\Omega_f^+$, $\delta_E=1$ or $\delta_E=2$ is the number of connected components of $E(\mathbb R)$. Let $p$ be any prime of good reduction for $E$, and let $a_p(E)$ be the trace of Frobenius at $p$ on $E$, so that $\#E(\BF_p)=1+p-a_p(E)$.

We introduce the following fundamental tools.
\begin{lemma}\label{lem2.2}
Let
\begin{equation}\label{G_k}
G_k(n)=\left(\frac{1-i}{2}+\left(\frac{-1}{n}\right)\frac{1+i}{2}\right)\sum_{a \bmod n}\left(\frac{a}{n}\right)e\left(\frac{a k}{n}\right).
\end{equation}
The sum $G_k(n)$ appeared in the work of Soundararajan\cite{S}. For $m, n$ relatively prime odd integers, $G_k(mn)=G_k(m)G_k(n)$, and for $p^\alpha \| k$ (set $\alpha=\infty$ for $k=0$), then
\begin{equation*}
G_k\left(p^\beta\right)=
\begin{cases}
0, & \text { if } \beta \leq \alpha \text { is odd, } \\
\varphi\left(p^\beta\right), & \text { if } \beta \leq \alpha \text { is even, } \\
-p^\alpha, & \text { if } \beta=\alpha+1 \text { is even, } \\
\left(\frac{k p^{-\alpha}}{p}\right) p^\alpha \sqrt{p}, & \text { if } \beta=\alpha+1 \text { is odd, } \\
0, & \text { if } \beta \geq \alpha+2 .
\end{cases}
\end{equation*}
Note that $G_0(n)=\varphi(n)$ when $n$ is a perfect square, and vanishes otherwise.
\end{lemma}
\begin{lemma}[Poisson summation formula]\label{lem2.3}
Let $F$ be a Schwartz class function over the real numbers and suppose that $n$ is an odd integer. Then
\begin{equation}
\sum_{(d, 2)=1}\left(\frac{d}{n}\right)F\left(\frac{d}{Z}\right)=\frac{Z}{2n}\left(\frac{2}{n}\right)\sum_{k\in\mathbb{Z}}(-1)^k G_k(n)\check{F}\left(\frac{kZ}{2n}\right)
\end{equation}
where $G_k(n)$ is defined as in (\ref{G_k}), and the Fourier-type transform of $F$ is defined to be
\begin{equation}
\check{F}(y)=\int_{-\infty}^{\infty}(\cos (2\pi xy)+\sin (2\pi xy))F(x)dx.
\end{equation}
\end{lemma}
For the Poisson summation formula, see Lemma 2.3 in \cite{Li} or Lemma 2.6 in \cite{S}.

Referring to the Iwaniec and Kowalski's book\cite[Theorem 5.3]{I}, the $L$-function has the following approximate functional equation at the critical value. For $(d, 2q)=1$, if $w_f\chi_{8d}(-q)=1$, we have
\begin{equation*}
L\left(\tfrac{1}{2}, f\otimes\chi_{8d}\right)=(1+w_f\chi_{8d}(-q)=1)\sum_{n=1}^{+\infty}\frac{\lambda_f(n)\chi_{8d}(n)}{\sqrt{n}}W_f\left(\frac{n}{8|d|}\right)
\end{equation*}
where
\begin{equation}\label{eq.W,g}
W_f(x):=\frac{1}{2\pi i}\int_{(3)}\frac{g(s; q)}{s}x^{-s}ds,\quad
g(s; q):=\left(\frac{2\pi}{\sqrt{q}}\right)^{-s}\frac{\Gamma(\kappa/2+s)}{\Gamma(\kappa/2)}.
\end{equation}
Furthermore, away from the poles of the $\Gamma$-function, by the Stirling's formula \cite[p. 151, A.4.]{I}, we have for any bounded $\Re(s)$, and any $A>0$
\begin{equation}\label{eq.3.4}
g(s; q)\ll(1+|\Im(s)|)^{-A}.
\end{equation}
There exists a smooth real-valued function $G$ compactly supported on $[3/4, 2]$ which satisfies
\begin{equation}\label{eq.G}
\begin{aligned}
G(x)=1 &\text{ for all $x\in[1, 3/2]$},\\
G(x)+G(x/2)=1 &\text{ for all $x\in[1,3]$}.
\end{aligned}
\end{equation}
It is easy to see that for any bounded $\Re(s)$ and any $A>0$
\begin{equation}\label{eq.3.1}
\widetilde{G}(s)\ll (1+|\Im(s)|)^{-A}.
\end{equation}
For more detailed information, readers can refer to Warner's book\cite[Theorem 1.11 and Corollary]{Warner}.
Let $H$ be a positive integer. The function $F(x)$ defined by
\begin{equation}\label{eq.F}
F(x)=G(x)+G(x/2)+\ldots+G\left(x/2^H\right)
\end{equation}
satisfies $F(x)=1$ for all $x\in [1, 3\cdot 2^{H-1}]$ and support on $[3/4, 2^{H+1}]$. In particular, the function
\begin{equation}\label{eq.V}
V(x)=G(2x)+G(x)+G(x/2)
\end{equation}
satisfies $V(x)=1$ for all $x\in[1/2, 3]$. We have the smooth partition of unity
\begin{equation}
\sum_{H=0}^{\infty} G\left(\frac{x}{2^H}\right)=1
\end{equation}
for all $x\in [1,\infty)$. We now state two important lemmas.
\begin{lemma}\label{lem.6.2}
Let $\sum^{\flat}$ denotes a sum over fundamental discriminants. For $N\geq1$, $t\in\mathbb{R}$ and notation as above, we have
\begin{equation}\label{eq.2.1}
\sideset{}{^\flat}\sum_{M \leq|m|<2 M}\left|\sum_n \frac{\lambda_f(n)\chi_m(n)}{n^{1/2+i t}} G\left(\frac{n}{N}\right)\right|^2 \ll(1+|t|)^3 M\log(2+|t|),
\end{equation}
where the implied constant only depends on $f$.
\end{lemma}
\begin{lemma}\label{lem.6.3}
For any real $\mathcal{X}\geq1$, $N\geq1$, $t\in\mathbb{R}$, and positive integer $a$, we have
\begin{equation}\label{eq.2.2}
\sum_{\substack{(d, 2)=1\\0<|d|\leq\mathcal{X}}}\left|\sum_{(n, a)=1}\frac{\lambda_f(n)}{n^{1/2+it}}\left(\frac{8d}{n}\right)G\left(\frac{n}{N}\right)\right|^2\ll \tau(a)^5\mathcal{X}(1+|t|)^3\log(2+|t|),
\end{equation}
where $\tau(\cdot)$ is usually divisor function, the implied constant only depends on $f$.
\end{lemma}
The proofs refer to Section 5, and Lemma 6.3 in \cite{Li}, respectively. Li also remarks that the result extends to arbitrary congruence subgroups.

Using the theory of modular symbols, the author obtained the following result in \cite[Theorem 1.1, Theorem 4.2]{Zhai}, which is essential for our lower bound.
We refer to \cite{Cremona} or \cite{Manin} for the theory of modular symbols.
\begin{lemma}\label{thm-zhai}
Let $E$ be an optimal elliptic curve over $\mathbb Q$ with conductor $C$.
Let $M=\varepsilon q_1 q_2\cdots q_r$ be a product of $r$ odd distinct primes with $(M,C)=1$, where the sign $\varepsilon=\pm 1$ is chosen so that $M\equiv 1\pmod 4$.
We then have
\begin{equation*}
\operatorname{ord}_2\!\left(L(1, E^{(M)})/\Omega_{E^{(M)}}\right)
\ge t_E(M)-1-\operatorname{ord}_2(\nu_E),
\end{equation*}
where $t_E(M)=\#\{p\mid M: 2\mid \#E(\BF_p)\}$.
\end{lemma}
The author also claims that the result is valid for any elliptic curves. This yields a lower bound for the nonvanishing central value of the $L$-function of the elliptic curve; see Lemma \ref{lem-1} below. It serves as the key ingredient for our conditional lower bound of the mixed first moment.
\section{The proof of Theorem 1.1 and 1.2}
Let $f, g$ be normalized cuspidal Hecke newforms with trivial central character, odd levels $q_1, q_2$ and even weights $\kappa_1, \kappa_2$.

According to the approximate functional equation at the central value for $f, g$, then we have
\begin{equation*}
\sideset{}{^*}\sum_{\substack{(d, 2q_1 q_2)=1 \\ w_f\chi_{8d}(-q_1)=1 \\ w_g\chi_{8d}(-q_2)=1}} L\left(\frac{1}{2}, f\otimes\chi_{8d}\right)
L\left(\frac{1}{2}, g\otimes\chi_{8d}\right)J\left(\frac{8d}{X}\right)=\Rmnum{1}+\Rmnum{2}_f+\Rmnum{3}_g+\Rmnum{4}_{f, g},
\end{equation*}
where $\Rmnum{1}$, $\Rmnum{2}_f$, $\Rmnum{3}_g$, and $\Rmnum{4}_{f, g}$ are defined as follows,
\begin{equation*}
\Rmnum{1}:=\sideset{}{^*}\sum_{(d, 2q_1 q_2)=1}J\left(\frac{8d}{X}\right)\mathop{\sum\sum}_{n_1, n_2\geq1}
\frac{\lambda_f(n_1)\lambda_g(n_2)}{\sqrt{n_1n_2}}\chi_{8d}(n_1n_2)W_f\left(\frac{n_1}{8d}\right)W_g\left(\frac{n_2}{8d}\right),
\end{equation*}
\begin{equation*}
\Rmnum{2}_f:=w_f\sideset{}{^*}\sum_{(d, 2q_1 q_2)=1}J\left(\frac{8d}{X}\right)\mathop{\sum\sum}_{n_1, n_2\geq1}
\frac{\lambda_f(n_1)\lambda_g(n_2)}{\sqrt{n_1n_2}}\chi_{8d}(q_1n_1n_2)W_f\left(\frac{n_1}{8d}\right)W_g\left(\frac{n_2}{8d}\right),
\end{equation*}
\begin{equation*}
\Rmnum{3}_g:=w_g\sideset{}{^*}\sum_{(d, 2q_1 q_2)=1}J\left(\frac{8d}{X}\right)\mathop{\sum\sum}_{n_1, n_2\geq1}
\frac{\lambda_f(n_1)\lambda_g(n_2)}{\sqrt{n_1n_2}}\chi_{8d}(q_2 n_1n_2)W_f\left(\frac{n_1}{8d}\right)W_g\left(\frac{n_2}{8d}\right),
\end{equation*}
\begin{equation*}
\Rmnum{4}_{f, g}:=w_f w_g\sideset{}{^*}\sum_{(d, 2q_1 q_2)=1}J\left(\frac{8d}{X}\right)\mathop{\sum\sum}_{n_1, n_2\geq1}
\frac{\lambda_f(n_1)\lambda_g(n_2)}{\sqrt{n_1n_2}}\chi_{8d}(q_1 q_2n_1n_2)W_f\left(\frac{n_1}{8d}\right)W_g\left(\frac{n_2}{8d}\right).
\end{equation*}
Let $Q=1, q_1, q_2, q_1q_2$, it suffices to treat the following sum.
\begin{equation*}
\sideset{}{^*}\sum_{(d, 2q_1 q_2)=1}J\left(\frac{8d}{X}\right)\mathop{\sum\sum}_{n_1, n_2\geq1}
\frac{\lambda_f(n_1)\lambda_g(n_2)}{\sqrt{n_1n_2}}\chi_{8d}(Qn_1n_2)W_f\left(\frac{n_1}{8d}\right)W_g\left(\frac{n_2}{8d}\right).
\end{equation*}
A dyadic partition of unity using the functions $G$ (see formulas \eqref{eq.G}), it follows that the above expression is equal to
\begin{equation*}
\begin{aligned}
\sideset{}{^d}\sum_{N_1, N_2}\, \sideset{}{^*}\sum_{(d, 2q_1 q_2)=1}J\left(\frac{8d}{X}\right)\mathop{\sum\sum}_{n_1, n_2\geq1}
\frac{\lambda_f(n_1)\lambda_g(n_2)}{\sqrt{n_1n_2}}\chi_{8d}(Qn_1n_2)W_f\left(\frac{n_1}{8d}\right)W_g\left(\frac{n_2}{8d}\right)G\left(\frac{n_1}{N_1}\right)G\left(\frac{n_2}{N_2}\right).
\end{aligned}
\end{equation*}
where $\sideset{}{^d}\sum_{N_1, N_2}$ denotes the sum over $N_1=2^{e_1}$, $N_2=2^{e_2}$ for integer $e_1, e_2\geq0$.

By properties of the M\"{o}bius function, we may rewrite the above expression as
\begin{equation*}
\begin{aligned}
&\sideset{}{^d}\sum_{N_1, N_2} \sum_{(a, 2q_1 q_2)=1}\mu(a)\sum_{b\mid q_1 q_2}\mu(b)\mathop{\sum\sum}_{(n_1n_2, a)=1}
\frac{\lambda_f(n_1)\lambda_g(n_2)}{\sqrt{n_1n_2}}G\left(\frac{n_1}{N_1}\right)G\left(\frac{n_2}{N_2}\right)\\
&\times\sum_{(d, 2)=1}\chi_{8bd}(Qn_1 n_2)J\left(\frac{8a^2 b d}{X}\right)W_f\left(\frac{n_1}{8a^2bd}\right)W_g\left(\frac{n_2}{8a^2bd}\right).
\end{aligned}
\end{equation*}
We may decompose the above identity into the following form.
\begin{equation*}
\begin{aligned}
&\sideset{}{^d}\sum_{N_1, N_2} \left(\sum_{\substack{(a, 2q_1 q_2)=1 \\ a\leq Y(N_1, N_2)}}+\sum_{\substack{(a, 2q_1 q_2)=1 \\ a > Y(N_1, N_2)}}\right)\mu(a)
\sum_{b\mid q_1 q_2 }\mu(b)
\mathop{\sum\sum}_{(n_1n_2, a)=1}\frac{\lambda_f(n_1)\lambda_g(n_2)}{\sqrt{n_1n_2}}G\left(\frac{n_1}{N_1}\right)G\left(\frac{n_2}{N_2}\right)\\
&\times\sum_{(d, 2)=1}\chi_{8bd}(Qn_1 n_2)J\left(\frac{8a^2 b d}{X}\right)W_f\left(\frac{n_1}{8a^2bd}\right)W_g\left(\frac{n_2}{8a^2bd}\right),
\end{aligned}
\end{equation*}
here $Y(N_1, N_2)$ remains to be determined.
\subsection{The contribution of $a>Y(N_1, N_2)$}
\label{Section 1.1}
A dyadic partition of unity using the functions $G$ and $V$ (see formulas \eqref{eq.G} and \eqref{eq.V} respectively) and applying the Mellin inversion for $G(n_1/N_1)$ and $G(n_2/N_2)$, we have
\begin{equation*}
\begin{aligned}
&\mathop{\sum\sum}_{(n_1n_2, a)=1}\frac{\lambda_f(n_1)\lambda_g(n_2)}{\sqrt{n_1n_2}}G\left(\frac{n_1}{N_1}\right)G\left(\frac{n_2}{N_2}\right)
\sum_{(d, 2)=1}\chi_{8bd}(Qn_1 n_2)J\left(\frac{8a^2 b d}{X}\right)W_f\left(\frac{n_1}{8a^2bd}\right)W_g\left(\frac{n_2}{8a^2bd}\right)\\
&=\frac{1}{(2\pi i)^4}\int_{(c_1)}\int_{(c_2)}\int_{(c_3)}\int_{(c_4)}\sum_{(d, 2)=1}\chi_{8bd}(Q)(8a^2bd)^{u+v}J\left(\frac{8a^2bd}{X}\right)\\
&\quad\times\sum_{(n_1, a)=1}\frac{\lambda_f(n_1)}{n_1^{1/2+w_1}}\chi_{8bd}(n_1)V\left(\frac{n_1}{N_1}\right)
\sum_{(n_2, a)=1}\frac{\lambda_g(n_2)}{n_2^{1/2+w_2}}\chi_{8bd}(n_2)V\left(\frac{n_2}{N_2}\right) \\
&\quad\times\frac{g(u; q_1)g(v; q_2)}{uv}N_{1}^{w_1-u}N_{2}^{w_2-v}\widetilde{G}(w_1-u)\widetilde{G}(w_2-v)dudvdw_1dw_2.
\end{aligned}
\end{equation*}
We move the contour of the above integral to \(\Re(w_1)=\Re(w_2)=0\). Then the contribution of $a>Y(N_1, N_2)$ is
\begin{equation*}
\begin{aligned}
&=\sideset{}{^d}\sum_{N_1, N_2}\sum_{\substack{(a, 2q_1q_2)=1 \\ a > Y(N_1, N_2)}}\mu(a)\sum_{b\mid q_1 q_2}\mu(b)
\frac{1}{(2\pi i)^2(2\pi)^2}\int_{-\infty}^{+\infty}\int_{-\infty}^{+\infty}\int_{(c_3)}\int_{(c_4)}\\
&\times\sum_{(d, 2)=1}(8a^2bd)^{u+v}J\left(\frac{8a^2bd}{X}\right)
\sum_{(n_1, a)=1}\frac{\lambda_f(n_1)}{n_1^{1/2+iw_1'}}\chi_{8bd}(n_1)V\left(\frac{n_1}{N_1}\right)
\sum_{(n_2, a)=1}\frac{\lambda_g(n_2)}{n_2^{1/2+iw_2'}}\chi_{8bd}(n_2)V\left(\frac{n_2}{N_2}\right) \\
&\times \chi_{8bd}(Q)\frac{g(u; q_1)g(v; q_2)}{uv}N_{1}^{iw_1'-u}N_{2}^{iw_2'-v}\widetilde{G}(iw_1'-u)\widetilde{G}(iw_2'-v)dudvdw_1'dw_2'.
\end{aligned}
\end{equation*}
We decompose this into four parts: $N_1\leq X, N_2\leq X$; $N_1\leq X, N_2> X$; $N_1> X, N_2\leq X$; $N_1> X, N_2> X$.
With hindsight, we set
\begin{equation*}
Y(N_1, N_2)=
\begin{cases}
X^{\frac{1}{2}}/N_1^{\frac{1}{4}}N_2^{\frac{1}{4}}, & N_1\leq X, N_2\leq X;\\
X^{\frac{1}{4}}/N_1^{\frac{1}{4}}, & N_1\leq X, N_2> X;\\
X^{\frac{1}{4}}/N_2^{\frac{1}{4}}, & N_1> X, N_2\leq X;\\
1, & N_1> X, N_2> X.
\end{cases}
\end{equation*}

(1) When $N_1\leq X$, $N_2\leq X$, we now shift the contour of integration in $u$, $v$ to $\Re u=-1/2$, $\Re v=-1/2$. In this process, we encounter two poles at $u=0$ and $v=0$. The integral part is
\begin{align*}
&\ll \sideset{}{^d}\sum_{N_1\leq X} \sqrt{\frac{N_1}{X}} \sideset{}{^d}\sum_{N_2\leq X} \sqrt{\frac{N_2}{X}}\sum_{a > Y(N_1, N_2)}\sum_{b\mid q_1 q_2}
\int_{-\infty}^{+\infty}\int_{-\infty}^{+\infty}\int_{-\infty}^{+\infty}\int_{-\infty}^{+\infty}\\
&\times\sum_{(d, 2)=1}J\left(\frac{8a^2bd}{X}\right)\left|\sum_{(n_1, a)=1}\frac{\lambda_f(n_1)}{n_1^{1/2+iw_1'}}\chi_{8bd}(n_1)V\left(\frac{n_1}{N_1}\right)\right|
\left|\sum_{(n_2, a)=1}\frac{\lambda_g(n_2)}{n_2^{1/2+iw_2'}}\chi_{8bd}(n_2)V\left(\frac{n_2}{N_2}\right)\right|\\
&\times\frac{1}{(1+|t_1|)^{20}}\frac{1}{(1+|t_2|)^{20}}\frac{1}{(1+|w_1'-t_1|)^{10}}\frac{1}{(1+|w_2'-t_2|)^{10}}dt_1dt_2dw_1'dw_2'.
\end{align*}
The contribution from the residue term is
\begin{equation*}
\begin{aligned}
&\ll \sideset{}{^d}\sum_{N_1\leq X}\: \sideset{}{^d}\sum_{N_2\leq X} \sum_{a > Y(N_1, N_2)}\sum_{b\mid q_1 q_2}\int_{-\infty}^{+\infty}\int_{-\infty}^{+\infty}\\
&\times\sum_{(d, 2)=1}J\left(\frac{8a^2bd}{X}\right)\left|\sum_{(n_1, a)=1}\frac{\lambda_f(n_1)}{n_1^{1/2+iw_1'}}\chi_{8bd}(n_1)V\left(\frac{n_1}{N_1}\right)\right|
\left|\sum_{(n_2, a)=1}\frac{\lambda_g(n_2)}{n_2^{1/2+iw_2'}}\chi_{8bd}(n_2)V\left(\frac{n_2}{N_2}\right)\right|\\
&\times\frac{1}{(1+|w_1'|)^{10}}\frac{1}{(1+|w_2'|)^{10}}dw_1'dw_2'.
\end{aligned}
\end{equation*}
Futhermore, by the lemma \ref{lem.6.3} and Cauchy--Schwarz inequality, the contribution from the contour integral is
\begin{equation}\label{eq.3.6}
\begin{aligned}
&\ll \sideset{}{^d}\sum_{N_1\leq X} \sqrt{\frac{N_1}{X}}\sideset{}{^d}\sum_{N_2\leq X} \sqrt{\frac{N_2}{X}}\frac{X}{Y(N_1, N_2)^{1-\varepsilon}}
\ll \sideset{}{^d}\sum_{N_1\leq X} \sqrt{\frac{N_1}{X}} \sideset{}{^d}\sum_{N_2\leq X} \sqrt{\frac{N_2}{X}}\frac{X}{Y(N_1, N_2)^{\frac{1}{2}}}\\
&\ll X^{\frac{3}{4}}\sideset{}{^d}\sum_{N_1\leq X} N_1^{\frac{1}{8}}\sqrt{\frac{N_1}{X}}\sideset{}{^d}\sum_{N_2\leq X} N_2^{\frac{1}{8}}\sqrt{\frac{N_2}{X}}\ll X.
\end{aligned}
\end{equation}
The contribution from the residue term is
\begin{equation}\label{eq.3.7}
\ll \sideset{}{^d}\sum_{N_1\leq X} \,\sideset{}{^d}\sum_{N_2\leq X} \frac{X}{Y(N_1, N_2)^{1-\varepsilon}}\ll X^{\frac{3}{4}}\sideset{}{^d}\sum_{N_1\leq X}\,\sideset{}{^d}\sum_{N_2\leq X} N_1^{\frac{1}{8}}N_2^{\frac{1}{8}}\ll X.
\end{equation}
We obtain the final ``$\ll$'' in \eqref{eq.3.6} and \eqref{eq.3.7} by the following inequality: for $\gamma\in\BR^{+}$ and bounded away from zero,
\begin{equation}\label{eq.3.10}
\sideset{}{^d}\sum_{N_1\leq X} N_1^{\gamma}\ll X^{\gamma},\quad \sideset{}{^d}\sum_{N_2\leq X} N_2^{\gamma}\ll X^{\gamma}.
\end{equation}

(2) When $N_1\leq X$, $N_2> X$, we shift the contour of integration in $u$, $v$ to $\Re u=-1/2$, $\Re v=1$. In this process, we encounter one pole at $u=0$. Similarly, by the lemma \ref{lem.6.3}, the contribution from the contour integral is
\begin{equation}\label{eq.3.8}
\ll \sideset{}{^d}\sum_{N_1\leq X} \sqrt{\frac{N_1}{X}} \sideset{}{^d}\sum_{N_2> X} \frac{X}{N_2}\frac{X}{Y(N_1, N_2)^{1-\varepsilon}}
\ll X^{\frac{7}{8}}\sideset{}{^d}\sum_{N_1\leq X} N_1^{\frac{1}{8}}\sqrt{\frac{N_1}{X}}\sideset{}{^d}\sum_{N_2> X} \frac{X}{N_2}\ll X,
\end{equation}
the contribution from the residue term is
\begin{equation}\label{eq.3.9}
\ll \sideset{}{^d}\sum_{N_1\leq X} \sideset{}{^d}\sum_{N_2> X} \frac{X}{N_2}\frac{X}{Y(N_1, N_2)^{1-\varepsilon}}\ll X^{\frac{7}{8}}\sideset{}{^d}\sum_{N_1\leq X} N_1^{\frac{1}{8}}\sideset{}{^d}\sum_{N_2> X} \frac{X}{N_2}\ll X.
\end{equation}
We obtain the final ``$\ll$'' in \eqref{eq.3.8} and \eqref{eq.3.9} by \eqref{eq.3.10} and the following inequality.
\begin{equation}\label{eq.3.11}
\sideset{}{^d}\sum_{N_2> X} \frac{X}{N_2}\ll 1.
\end{equation}
When $N_1> X$, $N_2\ll X$, the argument is similar to part (2).

(3) Finally, when $N_1>X$, $N_2>X$, we now shift the contour of integration in $u$, $v$ to $\Re u=1$, $\Re v=1$. From \eqref{eq.3.11}, the contribution from the contour integral is
\begin{equation}
\ll \sideset{}{^d}\sum_{N_1> X} \frac{X}{N_1} \sideset{}{^d}\sum_{N_2> X} \frac{X}{N_2}\frac{X}{Y(N_1, N_2)^{1-\varepsilon}}\ll X.
\end{equation}
\subsection{The contribution of $a\leq Y(N_1, N_2)$}
Let $\Phi(x)=J(x)W_f(\frac{n_1}{xX})W_g(\frac{n_2}{xX})$. It follows from Poisson summation formula that
\begin{equation*}
\begin{aligned}
&\sideset{}{^d}\sum_{N_1, N_2} \sum_{\substack{(a, 2q_1 q_2)=1 \\ a\leq Y(N_1, N_2)}}\mu(a)\sum_{b\mid q_1 q_2}\mu(b)
\mathop{\sum\sum}_{(n_1n_2, a)=1}\frac{\lambda_f(n_1)\lambda_g(n_2)}{\sqrt{n_1n_2}}G\left(\frac{n_1}{N_1}\right)G\left(\frac{n_2}{N_2}\right)\\
&\times\sum_{(d, 2)=1}\chi_{8bd}(Qn_1 n_2)J\left(\frac{8a^2 b d}{X}\right)W_f\left(\frac{n_1}{8a^2bd}\right)W_g\left(\frac{n_2}{8a^2bd}\right)\\
&=\frac{X}{16} \sideset{}{^d}\sum_{N_1, N_2}\sum_{\substack{(a, 2q_1 q_2)=1\\a\leq Y(N_1, N_2)}}\frac{\mu(a)}{a^2}\sum_{b\mid q_1 q_2 }
\frac{\mu(b)}{b}\mathop{\sum\sum}_{(n_1n_2, 2a)=1}
\frac{\lambda_f(n_1)\lambda_g(n_2)}{\sqrt{n_1n_2}}\left(\frac{b}{Qn_1n_2}\right)G\left(\frac{n_1}{N_1}\right)G\left(\frac{n_2}{N_2}\right)\\
&\quad\times\sum_{k\in\mathbb{Z}}(-1)^k\frac{G_k(Qn_1n_2)}{Qn_1n_2}\check{\Phi}\left(\frac{kX}{16a^2b Qn_1n_2}\right).
\end{aligned}
\end{equation*}
Here, $\check{\Phi}$ is defined as follows
\begin{equation*}
\check{\Phi}\left(\frac{kX}{16a^2bQn_1n_2}\right)=\int_{-\infty}^{+\infty}(\cos+\sin)\left(\frac{2\pi x\cdot kX}{16a^2bQn_1n_2}\right)
J(x)W_f\left(\frac{n_1}{xX}\right)W_g\left(\frac{n_2}{xX}\right)dx.
\end{equation*}
Note that $G_0(n)=\varphi(n)$ when $n$ is a perfect square, and vanishes otherwise. The above may then be written as the following sum:
\begin{equation*}
\begin{aligned}
&\frac{X}{16}\sideset{}{^d}\sum_{N_1, N_2}\sum_{\substack{(a, 2q_1 q_2)=1\\ a\leq Y(N_1, N_2)}}\frac{\mu(a)}{a^2}\sum_{\substack{b\mid q_1 q_2 \\ (b, Q)=1}}\frac{\mu(b)}{b}
\mathop{\sum\sum}_{\substack{(n_1n_2, 2ab)=1\\ Qn_1n_2=\square}}\frac{\lambda_f(n_1)\lambda_g(n_2)}{\sqrt{n_1n_2}}\prod_{p\mid Qn_1n_2}\left(1-\frac{1}{p}\right)
G\left(\frac{n_1}{N_1}\right)G\left(\frac{n_2}{N_2}\right)\check{\Phi}(0)\\
&\quad+\frac{X}{16}\sideset{}{^d}\sum_{N_1, N_2}\sum_{\substack{(a, 2q_1 q_2)=1\\ a\leq Y(N_1, N_2)}}\frac{\mu(a)}{a^2}\sum_{b\mid q_1 q_2 }\frac{\mu(b)}{b}
\mathop{\sum\sum}_{(n_1n_2, 2a)=1}\frac{\lambda_f(n_1)\lambda_g(n_2)}{\sqrt{n_1n_2}}\left(\frac{b}{Qn_1n_2}\right)G\left(\frac{n_1}{N_1}\right)G\left(\frac{n_2}{N_2}\right)\\
&\quad\times\sum_{k\neq0}(-1)^k\frac{G_k(Qn_1n_2)}{Qn_1n_2}\check{\Phi}\left(\frac{kX}{16a^2bQn_1n_2}\right).
\end{aligned}
\end{equation*}
\subsubsection{The contribution of diagonal, square term}
\begin{proposition}\label{pro. 3.1}
With notation as above, we have
\begin{equation*}
\begin{aligned}
&\frac{X}{16}\sideset{}{^d}\sum_{N_1, N_2}\sum_{\substack{(a, 2q_1 q_2)=1\\ a\leq Y(N_1, N_2)}}\frac{\mu(a)}{a^2}\sum_{\substack{b\mid q_1 q_2 \\ (b, Q)=1}}\frac{\mu(b)}{b}
\mathop{\sum\sum}_{\substack{(n_1n_2, 2ab)=1\\ Qn_1n_2=\square}}\frac{\lambda_f(n_1)\lambda_g(n_2)}{\sqrt{n_1n_2}}\prod_{p\mid Qn_1n_2}\left(1-\frac{1}{p}\right)
G\left(\frac{n_1}{N_1}\right)G\left(\frac{n_2}{N_2}\right)\check{\Phi}(0)\\
&=
\begin{cases}
O(X), & \text{if }f\neq g;\\
\frac{X\log X}{2\pi^2\zeta(2)}\widetilde{J}(1)L(1, \operatorname{sym}^2 f)^3 Z_1^*\left(1/2, 1/2; Q \right)+O(X), & \text{if } f=g,
\end{cases}
\end{aligned}
\end{equation*}
where the implied constant in the $O$-term depends on $J$, $f, g$, and $Z_1^*\left(1/2, 1/2 ; Q\right)$ is given below in formula \eqref{eq.z_q'}.
\end{proposition}
\begin{proof}
Note that
\begin{equation*}
\begin{aligned}
\sum_{\substack{a \leq Y(N_1, N_2) \\ \left(a, 2 n_1 n_2 q_1 q_2\right)=1}} \frac{\mu(a)}{a^2}
& =\frac{8}{\pi^2} \prod_{p \mid q_1 q_2 n_1 n_2}\left(1-\frac{1}{p^2}\right)^{-1}-\sum_{\substack{a > Y(N_1, N_2) \\ \left(a, 2 n_1 n_2 q_1 q_2\right)=1}} \frac{\mu(a)}{a^2},
\end{aligned}
\end{equation*}
\begin{equation*}
\sum_{\substack{b\mid q_1 q_2 \\ (b, Qn_1 n_2)=1}}\frac{\mu(b)}{b}=\prod_{\substack{p\mid q_1 q_2 \\ p\nmid Qn_1n_2}}\left(1-\frac{1}{p}\right).
\end{equation*}
Switching the order of summation, then the main contribution from the diagonal, square term is
\begin{equation}\label{eq.main-term}
\begin{aligned}
&=\frac{X}{2\pi^2}\mathop{\sum\sum}_{\substack{(n_1n_2, 2)=1\\ Qn_1n_2=\square}}\frac{\lambda_f(n_1)\lambda_g(n_2)}{\sqrt{n_1n_2}}\prod_{p\mid q_1 q_2n_1n_2}\frac{p}{p+1}\int_{0}^{+\infty}
J(x)W_f\left(\frac{n_1}{xX}\right)W_g\left(\frac{n_2}{xX}\right)dx.
\end{aligned}
\end{equation}
The remaining contribution of the diagonal, square term is
\begin{equation}\label{eq.3.13}
-\frac{X}{16}\sideset{}{^d}\sum_{N_1, N_2}\sum_{\substack{(a, 2q_1 q_2)=1\\ a> Y(N_1, N_2)}}\frac{\mu(a)}{a^2}
\mathop{\sum\sum}_{\substack{(n_1n_2, 2a)=1\\ Qn_1n_2=\square}}\frac{\lambda_f(n_1)\lambda_g(n_2)}{\sqrt{n_1n_2}}\prod_{p\mid q_1q_2n_1n_2}\left(1-\frac{1}{p}\right)
G\left(\frac{n_1}{N_1}\right)G\left(\frac{n_2}{N_2}\right)\check{\Phi}(0)
\end{equation}
Let
\begin{equation*}
Z_1(u, v; Q)=\mathop{\sum\sum}_{\substack{Qn_1 n_2=\square \\ \left(n_1 n_2, 2\right)=1}}\frac{\lambda_f\left(n_1\right) \lambda_g\left(n_2\right)}{n_1^{1/2+u} n_2^{1/2+v}}
\prod_{p \mid q_1 q_2 n_1 n_2}\left(1-\frac{1}{p+1}\right),
\end{equation*}
and
\begin{equation*}
Z_2(u, v; Q)=\mathop{\sum\sum}_{\substack{Qn_1 n_2=\square \\ \left(n_1 n_2, 2a\right)=1}}\frac{\lambda_f\left(n_1\right) \lambda_g\left(n_2\right)}{n_1^{1/2+u} n_2^{1/2+v}}
\prod_{p \mid q_1 q_2 n_1 n_2}\left(1-\frac{1}{p}\right).
\end{equation*}
By the multiplicativity of the Fourier coefficients, let $Q^*$ denote the square free part of $Q$, we have
\begin{equation*}
\begin{aligned}
Z_1(u, v; Q)&=\prod_{p\nmid 2q_1 q_2}\left\{1+\frac{p}{p+1}\left(\frac{\lambda_f(p^2)}{p^{1+2u}}+\frac{\lambda_g(p^2)}{p^{1+2v}}+\frac{\lambda_f(p)\lambda_g(p)}{p^{1+u+v}}\right)+
\frac{p}{p+1}\sum_{i+j=2m\geq 4}\frac{\lambda_f(p^i)\lambda_g(p^j)}{p^{i(1/2+u)}p^{j(1/2+v)}}\right\} \\
&\quad\times\prod_{p\nmid 2Q^*,\ p\mid q_1 q_2}\frac{p}{p+1}\left\{1+\sum_{i+j=2m\geq 2}\frac{\lambda_f(p^i)\lambda_g(p^j)}{p^{i(1/2+u)}p^{j(1/2+v)}}\right\}\\
&\quad\times\prod_{p\nmid 2,\ p\mid q_1 q_2,\ p\mid Q^*}\frac{p}{p+1}\sum_{i+j=2m+1,\, m\geq 0}\frac{\lambda_f(p^i)\lambda_g(p^j)}{p^{i(1/2+u)}p^{j(1/2+v)}}.
\end{aligned}
\end{equation*}
The same argument applies to $Z_2(u, v; Q)$. Hence, for $i=1, 2$, we have
\begin{equation}\label{eq.z_q'}
\begin{aligned}
Z_i(u, v; Q)= & \frac{L(1+u+v, f\times g)}{\zeta(2+2u+2v)}L\left(1+2u, \operatorname{sym}^2 f\right) L\left(1+2v, \operatorname{sym}^2 g\right)Z_i^*\left(\tfrac{1}{2}+u, \tfrac{1}{2}+v; Q\right),
\end{aligned}
\end{equation}
where the Euler product for $Z_i^*(1/2+u, 1/2+v; Q)$ converges absolutely in the region $\Re u, \Re v \geq -1/4+\varepsilon$. Moreover, in the same region $Z_2^*\left(1/2+u, 1/2+v; Q\right)\ll \tau(a)$, where the implied constant may depend only on $f$, $g$ and $\varepsilon$, and $Z_i^*\left(1/2, 1/2; 1\right)\neq 0$. Here $L(s, f\times g)$ denotes the Rankin--Selberg $L$-function. Note that $L(s, f\times f)=\zeta(s)L(s, \operatorname{sym}^2 f)$, while $L(s, f\times g)$ is entire for $f\neq g$. Since $\Re(2+2u+2v)\geq 1+4\varepsilon$, both $\zeta(2+2u+2v)$ and its reciprocal are bounded in the above region.

Then \eqref{eq.main-term} can be expressed as
\begin{equation}\label{eq3.0}
\frac{X}{2\pi^2}\frac{1}{(2\pi i)^2}\int_{(c_1)}\int_{(c_2)}\frac{g(u; q_1)g(v; q_2)}{uv}X^{u+v}Z_1\left(u, v; Q\right)\widetilde{J}(u+v+1)dudv.
\end{equation}
Shifting the contour of integration to $\Re u=1/10$, $\Re v=-1/5$ in (\ref{eq3.0}), if $f\neq g$, we encounter one pole along the way: $v=0$; if $f=g$, we encounter two poles along the way: $v=0, v=-u$.

Applying the convexity bound for the $L$-functions, the contribution of the remaining integral at $\Re u=1/10$, $\Re v=-1/5$ contributes $\ll X^{\frac{9}{10}}$. The contribution of $v=0$ for $f\neq g$ is
\begin{equation}\label{eq.3.3}
\begin{aligned}
&\frac{X}{2\pi^2}L(1, \operatorname{sym}^2 g)\frac{1}{2\pi i}\int_{(1/10)}\frac{g(u; q_1)}{u}X^u\widetilde{J}(1+u)\\
&\times L(1+2u, \operatorname{sym}^2 f)\frac{L(1+u, f\times g)}{\zeta(2+2u)}Z_1^*\left(\tfrac{1}{2}+u, \tfrac{1}{2}; Q\right)du.
\end{aligned}
\end{equation}
The contribution of $v=0$ for $f=g$ is
\begin{equation}\label{eq.3.12}
\begin{aligned}
&\frac{X}{2\pi^2}L(1, \operatorname{sym}^2 f)\frac{1}{2\pi i}\int_{(1/10)}\frac{g(u; q_1)}{u}X^u\widetilde{J}(1+u)\\
&\times \zeta(1+u)\zeta(2+2u)^{-1}L(1+2u, \operatorname{sym}^2 f)L(1+u, \operatorname{sym}^2 f)Z_1^*\left(\tfrac{1}{2}+u, \tfrac{1}{2}; Q\right)du.
\end{aligned}
\end{equation}
The contribution of $v=-u$ for $f=g$ is
\begin{equation*}
\begin{aligned}
&\frac{X}{2\pi^2}\widetilde{J}(1)L(1, \operatorname{sym}^2 f)\zeta(2)^{-1}\frac{1}{2\pi i}\int_{(1/10)}\frac{g(u; q_1)g(-u; q_1)}{u(-u)}\\
&\times L(1+2u, \operatorname{sym}^2 f)L(1-2u, \operatorname{sym}^2 f)Z_1^*\left(\tfrac{1}{2}+u, \tfrac{1}{2}-u; Q\right)du\\
&\ll X.
\end{aligned}
\end{equation*}
For \eqref{eq.3.3} and \eqref{eq.3.12}, we similarly shift to $\Re u=-1/5+\varepsilon$, the contour giving a contribution of $\ll X^{\frac{4}{5}+\varepsilon}$, the residue at $u=0$ for $f\neq g$ gives
\begin{equation*}
\begin{aligned}
&\frac{X}{2\pi^2\zeta(2)}\widetilde{J}(1)L(1, f\times g)L(1, \operatorname{sym}^2 f)L(1, \operatorname{sym}^2 g) Z_1^*\left(\tfrac{1}{2}, \tfrac{1}{2}; Q\right)=O(X),
\end{aligned}
\end{equation*}
while the residue at $u=0$ for $f=g$ gives
\begin{equation*}
\frac{X\log X}{2\pi^2\zeta(2)}\widetilde{J}(1)L(1, \operatorname{sym}^2 f)^3 Z_1^*\left(\tfrac{1}{2}, \tfrac{1}{2}; Q\right)+O(X).
\end{equation*}

For the remaining part \eqref{eq.3.13}, the argument proceeds as follows whether $f$ and $g$ are equal or not. Recall that the contribution arising from the remaining part is
\begin{equation*}
\ll \left|X\sideset{}{^d}\sum_{N_1, N_2} \sum_{\substack{(a, 2q_1 q_2)=1\\ a> Y(N_1, N_2)}}\frac{\mu(a)}{a^2}
\mathop{\sum\sum}_{\substack{(n_1n_2, 2a)=1\\ Qn_1n_2=\square}}\frac{\lambda_f(n_1)\lambda_g(n_2)}{\sqrt{n_1n_2}}
\prod_{p\mid q_1 q_2n_1n_2}\left(1-\frac{1}{p}\right)G\left(\frac{n_1}{N_1}\right)G\left(\frac{n_2}{N_2}\right)\check{\Phi}(0)\right|.
\end{equation*}
The expression inside the absolute value is equal to
\begin{equation}\label{eq.3.2}
\begin{aligned}
&X\sideset{}{^d}\sum_{N_1, N_2}\sum_{\substack{(a, 2q_1 q_2)=1\\ a> Y(N_1, N_2)}}\frac{\mu(a)}{a^2}\frac{1}{(2\pi i)^4}
\int_{(c_1)}\int_{(c_2)}\int_{(c_3)}\int_{(c_4)}\frac{g(u; q_1)g(v; q_2)}{uv}N_{1}^{w_1-u}N_{2}^{w_2-v}X^{u+v}\widetilde{J}(u+v+1)\\
&\times\widetilde{G}(w_1-u)\widetilde{G}(w_2-v)\sum_{\substack{(n_1 n_2, 2a)=1 \\ Qn_1n_2=\square}}\frac{\lambda_f(n_1)\lambda_g(n_2)}{n_1^{1/2+w_1}n_2^{1/2+w_2}}
\prod_{p\mid q_1 q_2n_1n_2}\left(1-\frac{1}{p}\right) dudvdw_1dw_2
\end{aligned}
\end{equation}
We shift the contours to $\Re(w_1)=-1/5$, $\Re(w_2)=1/10$. It follows from \eqref{eq.z_q'} that the contour integral term arising from \eqref{eq.3.2} is
\begin{equation}\label{eq.3.14}
\begin{aligned}
&X\sideset{}{^d}\sum_{N_1, N_2}\sum_{\substack{(a, 2q_1 q_2)=1\\ a> Y(N_1, N_2)}}\frac{\mu(a)}{a^2}\frac{1}{(2\pi i)^2 (2\pi)^2}
\int_{(\frac{1}{10})}\int_{(-\frac{1}{5})}\int_{(c_3)}\int_{(c_4)}N_{1}^{-\frac{1}{5}+iw_1'-u}N_{2}^{\frac{1}{10}+iw_2'-v}X^{u+v}\\
&\times\widetilde{J}(u+v+1)\frac{g(u; q_1)g(v; q_2)}{uv}\widetilde{G}(-\tfrac{1}{5}+iw_1'-u)\widetilde{G}(\tfrac{1}{10}+iw_2'-v)\\
&\times L(\tfrac{3}{5}+2iw_1', \operatorname{sym}^2 f)L(\tfrac{6}{5}+2iw_2', \operatorname{sym}^2 g)
\frac{L(\tfrac{9}{10}+i(w_1'+w_2'), f\times g)}{\zeta(\tfrac{9}{5}+2i(w_1'+w_2'))}\\
&\times Z_2^*(\tfrac{1}{2}-\tfrac{1}{5}+iw_1', \tfrac{1}{2}+\tfrac{1}{10}+iw_2'; Q) dudvdw_1' dw_2',
\end{aligned}
\end{equation}
while the contribution from $w_1=-w_2$ vanishes for $f\neq g$, and is given, for $f=g$, by
\begin{equation}\label{eq.3.15}
\begin{aligned}
& X\sideset{}{^d}\sum_{N_1, N_2}\sum_{\substack{(a, 2q_1 q_2)=1\\ a> Y(N_1, N_2)}}\frac{\mu(a)}{a^2}\frac{L(1, \operatorname{sym}^2 f)\zeta(2)^{-1}}{(2\pi i)^2 2\pi}
\int_{(\frac{1}{10})}\int_{(c_3)}\int_{(c_4)}N_{1}^{-\frac{1}{10}-iw_2'-u}N_{2}^{\frac{1}{10}+iw_2'-v}X^{u+v}\\
&\times\widetilde{J}(u+v+1)\frac{g(u; q_1)g(v; q_2)}{uv}\widetilde{G}(-\tfrac{1}{10}-iw_2'-u)\widetilde{G}(\tfrac{1}{10}+iw_2'-v)\\
&\times L(\tfrac{4}{5}-2iw_2', \operatorname{sym}^2 f)L(\tfrac{6}{5}+2iw_2', \operatorname{sym}^2 g)Z_2^*(\tfrac{1}{2}-\tfrac{1}{10}-iw_2', \tfrac{1}{2}+\tfrac{1}{10}+iw_2'; Q) dudv dw_2'
\end{aligned}
\end{equation}
Following the argument of Section \ref{Section 1.1}, for \(N_1\le X, N_2\le X\), we shift the contours to \(\Re(u)=\Re(v)=-1/2\);
for \(N_1\le X, N_2> X\), to \(\Re(u)=-1/2,\Re(v)=1\); for \(N_1> X, N_2\le X\), to \(\Re(u)=1,\Re(v)=-1/2\); for \(N_1> X, N_2> X\), to \(\Re(u)=1,\Re(v)=1\).
Using the convexity bound of $L$-functions along with \eqref{eq.3.4} and \eqref{eq.3.1}, the expression \eqref{eq.3.14} admits the upper bound
\begin{equation*}
\begin{aligned}
&X^{\frac{7}{12}}\sideset{}{^d}\sum_{N_1\leq X} N_1^{-\frac{1}{5}+\frac{1}{2}+\frac{5}{24}}X^{-\frac{1}{2}}
\sideset{}{^d}\sum_{N_2\leq X} N_2^{\frac{1}{10}+\frac{1}{2}+\frac{5}{24}}X^{-\frac{1}{2}}
+X^{\frac{7}{12}}\sideset{}{^d}\sum_{N_1\leq X} N_1^{-\frac{1}{5}+\frac{5}{24}}\sideset{}{^d}\sum_{N_2\leq X} N_2^{\frac{1}{10}+\frac{5}{24}}\\
&+X^{\frac{19}{24}}\sideset{}{^d}\sum_{N_1> X} N_1^{-\frac{1}{5}-1}X \sideset{}{^d}\sum_{N_2\leq X}  N_2^{\frac{1}{10}+\frac{1}{2}+\frac{5}{24}}X^{-\frac{1}{2}}
+X^{\frac{19}{24}}\sideset{}{^d}\sum_{N_1> X} N_1^{-\frac{1}{5}-1}X \sideset{}{^d}\sum_{N_2\leq X} N_2^{\frac{1}{10}+\frac{5}{24}}\\
&+X^{\frac{19}{24}}\sideset{}{^d}\sum_{N_2> X} N_2^{\frac{1}{10}-1}X \sideset{}{^d}\sum_{N_1\leq X}  N_1^{-\frac{1}{5}+\frac{1}{2}+\frac{5}{24}}X^{-\frac{1}{2}}
+X^{\frac{19}{24}}\sideset{}{^d}\sum_{N_2> X} N_2^{\frac{1}{10}-1}X \sideset{}{^d}\sum_{N_1\leq X}  N_1^{-\frac{1}{5}+\frac{5}{24}}\\
&+X\sideset{}{^d}\sum_{N_1> X} N_1^{-\frac{1}{5}-1}X \sideset{}{^d}\sum_{N_2> X} N_2^{\frac{1}{10}-1}X \\
&\ll X^{\frac{9}{10}},
\end{aligned}
\end{equation*}
while \eqref{eq.3.15} is bounded above by
\begin{equation*}
\begin{aligned}
&X^{\frac{7}{12}}\sideset{}{^d}\sum_{N_1\leq X} N_1^{-\frac{1}{10}+\frac{1}{2}+\frac{5}{24}}X^{-\frac{1}{2}}
\sideset{}{^d}\sum_{N_2\leq X} N_2^{\frac{1}{10}+\frac{1}{2}+\frac{5}{24}}X^{-\frac{1}{2}}
+X^{\frac{7}{12}}\sideset{}{^d}\sum_{N_1\leq X} N_1^{-\frac{1}{10}+\frac{5}{24}}\sideset{}{^d}\sum_{N_2\leq X} N_2^{\frac{1}{10}+\frac{5}{24}}\\
&+X^{\frac{19}{24}}\sideset{}{^d}\sum_{N_1> X} N_1^{-\frac{1}{10}-1}X \sideset{}{^d}\sum_{N_2\leq X} N_2^{\frac{1}{10}+\frac{1}{2}+\frac{5}{24}}X^{-\frac{1}{2}}
+X^{\frac{19}{24}}\sideset{}{^d}\sum_{N_1> X} N_1^{-\frac{1}{10}-1}X \sideset{}{^d}\sum_{N_2\leq X}  N_2^{\frac{1}{10}+\frac{5}{24}}\\
&+X^{\frac{19}{24}}\sideset{}{^d}\sum_{N_2> X} N_2^{\frac{1}{10}-1}X \sideset{}{^d}\sum_{N_1\leq X}  N_1^{-\frac{1}{10}+\frac{1}{2}+\frac{5}{24}}X^{-\frac{1}{2}}
+X^{\frac{19}{24}}\sideset{}{^d}\sum_{N_2> X} N_2^{\frac{1}{10}-1}X \sideset{}{^d}\sum_{N_1\leq X} N_1^{-\frac{1}{10}+\frac{5}{24}}\\
&+X\sideset{}{^d}\sum_{N_1> X} N_1^{-\frac{1}{10}-1}X \sideset{}{^d}\sum_{N_2> X} N_2^{\frac{1}{10}-1}X \\
&\ll X.
\end{aligned}
\end{equation*}
The above two $\ll$-estimates follow from \eqref{eq.3.10} and the estimates below: for $\gamma\in\BR^{+}$ and bounded away from zero,
\begin{equation*}
\sideset{}{^d}\sum_{N_1> X} N_1^{-\gamma}\ll X^{-\gamma},\quad \sideset{}{^d}\sum_{N_2> X} N_2^{-\gamma} \ll X^{-\gamma}.
\end{equation*}
Consequently, the contribution of \eqref{eq.3.13} satisfies $\ll X$.
This completes the proof of the proposition.
\end{proof}
\subsubsection{The contribution of off-diagonal term}
Suppose that $2^l\|k$. Then $k$ can be written as $2^lk'$ with $(k', 2)=1$. Since $G_{4k}(n)=G_{k}(n)$ for odd $n$, $G_{2^lk'}(n)=G_{2^\delta k'}(n)$ where $\delta=0$ if $2\mid l$ and $\delta=1$ if $2\nmid l$. For convenience, we let $f_b$ and $g_b$ denote $f\otimes \chi_b$ and $g\otimes \chi_b$, respectively, and we retain the notation $k$ for $k'$. Then
\begin{align*}
&\quad\mathop{\sum\sum}_{(n_1n_2, 2a)=1}
\frac{\lambda_{f_b}(n_1)\lambda_{g_b}(n_2)}{\sqrt{n_1n_2}}G\left(\frac{n_1}{N_1}\right)G\left(\frac{n_2}{N_2}\right)\sum_{k\neq0}(-1)^k\frac{G_k(Qn_1n_2)}{Qn_1n_2}\check{\Phi}\left(\frac{kX}{16a^2bQn_1n_2}\right)\\
&=\sum_{\substack{2^lk\neq0\\(k, 2)=1}}(-1)^{2^lk}\mathop{\sum\sum}_{(n_1n_2, 2a)=1}\frac{\lambda_{f_b}(n_1)\lambda_{g_b}(n_2)}{\sqrt{n_1n_2}}\frac{G_{2^lk}(Qn_1n_2)}{Qn_1n_2}
\check{\Phi}\left(\frac{2^lkX}{16a^2bQn_1n_2}\right)G\left(\frac{n_1}{N_1}\right)G\left(\frac{n_2}{N_2}\right)\\
&=\sum_{l\geq0}\sum_{\substack{k\neq0\\(k, 2)=1}}(-1)^{2^lk}\mathop{\sum\sum}_{(n_1n_2, 2a)=1}
\frac{\lambda_{f_b}(n_1)\lambda_{g_b}(n_2)}{\sqrt{n_1n_2}}\frac{G_{2^\delta k}(Qn_1n_2)}{Qn_1n_2}
\check{\Phi}\left(\frac{2^lkX}{16a^2bQn_1n_2}\right)G\left(\frac{n_1}{N_1}\right)G\left(\frac{n_2}{N_2}\right)\\
&=-\sum_{\substack{k\neq0\\(k, 2)=1}}\mathop{\sum\sum}_{(n_1n_2, 2a)=1}
\frac{\lambda_{f_b}(n_1)\lambda_{g_b}(n_2)}{\sqrt{n_1n_2}}\frac{G_{k}(Qn_1n_2)}{Qn_1n_2}G\left(\frac{n_1}{N_1}\right)G\left(\frac{n_2}{N_2}\right)
\check{\Phi}\left(\frac{kX}{16a^2bQn_1n_2}\right)\\
&\quad+\sum_{l\geq1}\sum_{\substack{k\neq0\\(k, 2)=1}}\mathop{\sum\sum}_{(n_1n_2, 2a)=1}\frac{\lambda_{f_b}(n_1)\lambda_{g_b}(n_2)}{\sqrt{n_1n_2}}
\frac{G_{2^\delta k}(Qn_1n_2)}{Qn_1n_2}\check{\Phi}\left(\frac{2^lkX}{16a^2bQn_1n_2}\right)G\left(\frac{n_1}{N_1}\right)G\left(\frac{n_2}{N_2}\right).
\end{align*}
Let
\begin{equation*}
T_{l}=\sum_{\substack{k\neq0\\(k, 2)=1}}\mathop{\sum\sum}_{(n_1n_2,\, 2a)=1}\frac{\lambda_{f_b}(n_1)\lambda_{g_b}(n_2)}{\sqrt{n_1n_2}}\frac{G_{2^\delta k}(Qn_1n_2)}{Qn_1n_2}
\check{\Phi}\left(\frac{2^lkX}{16a^2bQn_1n_2}\right)G\left(\frac{n_1}{N_1}\right)G\left(\frac{n_2}{N_2}\right).
\end{equation*}
Combining the above, the off-diagonal term is
\begin{equation}\label{eq.3.17}
=\frac{X}{16}\sideset{}{^d}\sum_{N_1, N_2}\sum_{\substack{(a,\, 2q_1 q_2)=1\\ a\leq Y(N_1, N_2)}}\frac{\mu(a)}{a^2}
\sum_{b\mid q_1 q_2}\frac{\mu(b)}{b}\left(\frac{b}{Q}\right)\left(-T_0+\sum_{l\geq 1}T_l\right)
\end{equation}
A dyadic partition of unity using the functions $G$, $V$ as shown in \eqref{eq.G}, \eqref{eq.V}, then
\begin{equation*}
\begin{aligned}
T_{l}&=\frac{1}{(2\pi i)^2(2\pi)^2}\int_{(c_1)}\int_{(c_2)}\int_{-\infty}^{+\infty}\int_{-\infty}^{+\infty}\widetilde{G}(it_1-u)\widetilde{G}(it_2-v)\\
&\quad\times N_1^{it_1-u}N_2^{it_2-v}\frac{g(u; q_1)g(v; q_2)}{uv}X^{u+v}T(N_1, N_2; 2^l/8a^2bQ, t_1, t_2, u, v)dt_1dt_2dudv,
\end{aligned}
\end{equation*}
where $T(N_1, N_2; \theta, t_1, t_2, u, v)$ is given by 
\begin{equation*}
\begin{aligned}
T(N_1, N_2; \theta, t_1, t_2, u, v)&=\sum_{\substack{k\neq0\\(k, 2)=1}}\mathop{\sum\sum}_{(n_1n_2, 2a)=1}
\frac{\lambda_{f_b}(n_1)\lambda_{g_b}(n_2)}{n_1^{1/2+it_1}n_2^{1/2+it_2}}\frac{G_{2^\delta k}(Qn_1n_2)}{Qn_1n_2}\\
&\quad\times\check{J}_{u+v}\left(\frac{kX\theta}{2n_1n_2}\right)V\left(\frac{n_1}{N_1}\right)V\left(\frac{n_2}{N_2}\right),
\end{aligned}
\end{equation*}
the Fourier-type transform of $J_{u+v}$ is given by
\begin{equation*}
\check{J}_{u+v}\left(\frac{2^lkX}{16a^2bQn_1n_2}\right)=\int_{-\infty}^{+\infty}(\cos+\sin)\left(\frac{2\pi x\cdot2^lkX}{16a^2bQn_1n_2}\right)J(x)x^{u+v}dx.
\end{equation*}
Since $J_{u+v}$ is supported on $(0, \infty)$, by Mellin inversion and using (17.43.3, 17.43.4) of \cite{GR} (for detailed process, please refer to \cite[p. 1104]{SY}), we have
\begin{equation*}
\check{J}_{u+v}\left(\frac{2^lkX}{16a^2bQn_1n_2}\right)=\frac{1}{2\pi i}\int_{(2)}\widetilde{J}(u+v+1-s)\Gamma(s)(\cos+\sgn(k)\sin)\left(\frac{\pi s}{2}\right)\left(\frac{2\pi |k|X\cdot2^l}{16a^2bQn_1n_2}\right)^{-s}ds.
\end{equation*}
The estimation of $T(N_1, N_2; \theta, t_1, t_2, u, v)$ is shown by the following Lemma.
\begin{lemma}\label{lem.TN1N2}
With notation as above, for $-9/2\leq\Re u, \Re v\leq 9/2$, we have
\begin{equation*}
T(N_1, N_2; \theta, t_1, t_2, u, v)\ll_{q_1, q_2}\frac{a^\varepsilon\sqrt{N_1N_2}}{\theta X}(1+|t_1|)^{2}(1+|t_2|)^{2}(1+|u|)^{14}(1+|v|)^{14}.
\end{equation*}
\end{lemma}
\begin{proof}
We sketch the proof.

We apply the Mellin inversion to $G(n_1/N_1)$, $G(n_2/N_2)$, then $T(N_1, N_2; \theta, t_1, t_2, u, v)$ is a finite sum of terms of the form
\begin{equation*}
\begin{aligned}
\mathbb{T}&=\frac{1}{(2\pi i)^3}\int_{(\frac{3}{2})}\int_{(2)}\int_{(2)}\sum_{\substack{k \neq 0\\(k, 2)=1}}\left(\frac{2}{2\pi\theta X|k|}\right)^s\widetilde{J}(u+v+1-s) \Gamma(s)\left(\cos+\sgn(k)\sin\right)\left(\frac{\pi s}{2}\right)\\
&\quad\times\mathop{\sum\sum}_{\substack{n_1, n_2 \\ \left(n_1 n_2, 2a\right)=1}}\frac{\lambda_f\left(n_1\right) \lambda_f\left(n_2\right)}{n_1^{1/2-s+it_1+w_1} n_2^{1/2-s+it_2+w_2}}
\frac{G_{2^\delta k}\left(Qn_1 n_2\right)}{Qn_1 n_2}\widetilde{G}(w_1)\widetilde{G}(w_2)N_{1}^{w_1}N_{2}^{w_2}dw_1dw_2ds.
\end{aligned}
\end{equation*}
Further, we write $2^\delta k=k_1k_{2}^{2}$, where $(k_2, 2)=1$ and $v_2(k_1)=\delta$. Let $K=8N_1N_2/\theta X$. Therefore $\mathbb{T}$ reduces to the following sum,
\begin{equation*}
\begin{aligned}
&=\frac{1}{(2\pi i)^3}\int_{(\frac{3}{2})}\int_{(2)}\int_{(2)}\left(\sideset{}{^{\sharp}}\sum_{|k_1|\leq K }+\sideset{}{^{\sharp}}\sum_{|k_1|> K}\right)
\left(\frac{2}{2^{1-\delta}\pi\theta X|k_1|}\right)^s
\widetilde{J}(u+v+1-s)\widetilde{G}(w_1)\widetilde{G}(w_2)N_{1}^{w_1}N_{2}^{w_2}\\
&\quad\times \Gamma(s)\left(\cos+\sgn(k_1)\sin\right)\left(\frac{\pi s}{2}\right)H(1/2-s+it_1+w_1, 1/2-s+it_2+w_2, s; k_1, a)dw_1dw_2ds,
\end{aligned}
\end{equation*}
where ${\sum}^{\sharp}$ denotes the sum over square free integers with $v_2(k_1)=\delta$ and
\begin{equation*}
H(\rho_1, \rho_2, \rho_3; k_1, a):=\sum_{\substack{k_2\geq1\\(k_2, 2)=1}}\mathop{\sum\sum}_{\substack{n_1, n_2 \\ \left(n_1 n_2, 2a\right)=1}}\frac{\lambda_{f_b}\left(n_1\right) \lambda_{g_b}\left(n_2\right)}{n_1^{\rho_1} n_2^{\rho_2}k_{2}^{2\rho_3}}\frac{G_{k_1k_{2}^{2}}\left(Qn_1 n_2\right)}{Qn_1 n_2}.
\end{equation*} 
By multiplicativity, we may write
\begin{equation*}
H(\rho_1, \rho_2, \rho_3; k_1, a)=L\left(1/2+\rho_1, f_b \otimes \chi_m\right) L\left(1/2+\rho_2, g_b \otimes \chi_m\right)Y\left(\rho_1, \rho_2, \rho_3; k_1\right),
\end{equation*}
for
\begin{equation*}
\begin{aligned}
&\quad Y\left(\rho_1, \rho_2, \rho_3; k_1\right)
=\frac{\zeta(2+2\rho_1+2\rho_2)H_2(\rho_1, \rho_2, \rho_3)}{L\left(1+\rho_1+\rho_2, f_b\times g_b\right)L\left(1+2\rho_1, \operatorname{sym}^2 f_b\right) L\left(1+2\rho_2, \operatorname{sym}^2 g_b\right)}
\end{aligned}
\end{equation*}
where $m=k_1$ if $k_1\equiv1\pmod 4$ and $m=4k_1$ if $k_1\equiv2, 3\pmod 4$, $H_2(\rho_1, \rho_2, \rho_3)$ is analytic in the region $\Re \rho_1, \Re \rho_2\geq-\delta_0/2$ and $\Re\rho_3\geq1/2+\delta_0$ for any $0<\delta_0<1/3$. Moreover, in the same region, we have $H_2(\rho_1, \rho_2, \rho_3)\ll \tau(a)$, where the implied constant may depend on $\delta_0$ and $f, g$.
For detailed proofs, see \cite[Lemma 2.5]{Li}.

We may write a multiple Dirichlet series for $Y$ of the form
\begin{equation*}
Y\left(\rho_1, \rho_2, \rho_3; k_1\right)=\sum_{r_1, r_2, r_3}\frac{C(r_1, r_2, r_3)}{r_{1}^{\rho_1}r_{2}^{\rho_2}r_{3}^{2\rho_3}}.
\end{equation*}
Through a sequence of manipulations (see Li \cite[Section 5.1]{Li} or our earlier work \cite[Lemma 3.6]{W-Zh}), we obtain that $\mathbb{T}$ is a finite sum of terms of the form
\begin{equation}\label{eq.5.14}
\begin{aligned}
&{\sum_{R_1, R_2}}^d\frac{1}{(2\pi i)^3}\int_{(\frac{3}{2})}\int_{(2)}\int_{(2)}
\left(\sideset{}{^{\sharp}}\sum_{|k_1|\leq K}+\sideset{}{^{\sharp}}\sum_{|k_1|> K}\right)
\left(\frac{2}{2^{1-\delta}\pi\theta X|k_1|}\right)^s \Gamma(s)\left(\cos+\sgn(k_1)\sin\right)\left(\frac{\pi s}{2}\right)\\
&\times\widetilde{J}(u+v+1-s)\sum_{r_1, r_2, r_3}\frac{C(r_1, r_2, r_3)}
{r_{1}^{\frac{1}{2}+it_1+w_1}r_{2}^{\frac{1}{2}+it_2+w_2}r_{3}^{2s}}G\left(\frac{r_1}{R_1}\right)G\left(\frac{r_2}{R_2}\right)\widetilde{G}(w_1+s)\widetilde{G}(w_2+s)\\
&\times\mathop{\sum\sum}_{n_1, n_2}
\frac{\lambda_{f_b}(n_1)\chi_{m}(n_1)}{n_{1}^{1+it_1+w_1}}\frac{\lambda_{g_b}(n_2)\chi_{m}(n_2)}{n_{2}^{1+it_2+w_2}}G\left(\frac{n_1}{M_1}\right)G\left(\frac{n_2}{M_2}\right)N_{1}^{w_1+s}N_{2}^{w_2+s}dw_1dw_2ds
\end{aligned}
\end{equation}
where $M_i\asymp N_i/R_i$. Then $T(N_1, N_2; \theta, t_1, t_2, u, v)$ is a finite sum of terms of the form (\ref{eq.5.14}). When $|k_1|\leq K$, moving the contour of integration in $s$, $w_1$, $w_2$ to $\Re s=3/5$, $\Re w_1=-1/2$, $\Re w_2=-1/2$.
When $|k_1|> K$, moving the contour of integration in $s$, $w_1$, $w_2$ to $\Re s=6/5$, $\Re w_1=-1/2$, $\Re w_2=-1/2$. We only give the detailed proof for $|k_1|\leq K$, the case $|k_1|> K$ is analogous to the case $|k_1|\leq K$, hence we omit further details.

We write $w_1=-1/2+iw_{1}'$, $w_2=-1/2+iw_{2}'$ for real $w_{1}'$, $w_{2}'$. Following the proof of Li\cite[Lemma 5.7]{Li} and Zhou \cite[Lemma 5.2]{Zh} with minor modifications, we see that for $\Re s\geq3/5$ and real $w_{1}'$, $w_{2}'$
\begin{equation}\label{eq,5.7}
\begin{aligned}
&\left|\sum_{r_1, r_2, r_3}\frac{C(r_1, r_2, r_3)}
{r_{1}^{it_1+iw_{1}'}r_{2}^{it_2+iw_{2}'}r_{3}^{2s}}G\left(\frac{r_1}{R_1}\right)G\left(\frac{r_2}{R_2}\right)\right|\\
&\ll a^{\varepsilon}(1+|t_1|)^{1/5}(1+|t_2|)^{1/5}(1+|w_1'|)(1+|w_2'|)\exp(-c_1\sqrt{\log(R_{1}R_{2})}),
\end{aligned}
\end{equation}
where the implied constant and $c_1>0$ may depend on $f, g$. 

We have that the $|k_1|\leq K$ part of (\ref{eq.5.14}) is
\begin{equation}\label{eq.5.20}
\begin{aligned}
&\ll a^{\varepsilon}\left(\frac{2}{2^{1-\delta}\pi\theta X}\right)^{\frac{3}{5}}(N_1N_2)^{\frac{1}{10}}(1+|t_1|)^{\frac{1}{5}}(1+|t_2|)^{\frac{1}{5}}\sideset{}{^d}\sum_{R_1, R_2}\exp(-c_1\sqrt{\log (R_{1}R_{2})})\\
&\quad\times(1+|u|)^{14}(1+|v|)^{14}\int_{-\infty}^{+\infty}\int_{-\infty}^{+\infty}\frac{1}{(1+|w_1'|)^{5}(1+|w_2'|)^{5}}\sideset{}{^*}\sum_{|k_1|\leq K}\frac{1}{|k_1|^{3/5}}\\
&\quad\times\left|\sum_{n_1}\frac{\lambda_{f_b}(n_1)\chi_{m}(n_1)}{n_{1}^{\frac{1}{2}+it_1+iw_1'}}G\left(\frac{n_1}{M_1}\right)
\sum_{n_2}\frac{\lambda_{g_b}(n_2)\chi_{m}(n_2)}{n_{2}^{\frac{1}{2}+it_2+iw_2'}}G\left(\frac{n_2}{M_2}\right)\right|dw_1'dw_2'.
\end{aligned}
\end{equation}

We split the sum in $k_1$ into dyadic intervals of the form $\mathcal{K}_1\leq|k_1|<2\mathcal{K}_1$. An application of Cauchy--Schwarz inequality and Abel summation formula, together with Lemma \ref{lem.6.2}, we have
\begin{equation*}
\begin{aligned}
&\sideset{}{^*}\sum_{|k_1|\leq K}\frac{1}{|k_1|^{\frac{3}{5}}}\left|\sum_{n_1}\frac{\lambda_{f_b}(n_1)\chi_{m}(n_1)}{n_{1}^{\frac{1}{2}+it_1+iw_1'}}G\left(\frac{n_1}{M_1}\right)\right|
\left|\sum_{n_2}\frac{\lambda_{g_b}(n_2)\chi_{m}(n_2)}{n_{2}^{\frac{1}{2}+it_2+iw_2'}}G\left(\frac{n_2}{M_2}\right)\right|\\
&\ll K^{\frac{2}{5}}(1+|t_1|)^{\frac{16}{10}}(1+|t_2|)^{\frac{16}{10}}(1+|w_1'|)^2(1+|w_2'|)^2.
\end{aligned}
\end{equation*}
Substituting this estimate into \eqref{eq.5.20}, we obtain a bound of
\begin{equation*}
\ll\frac{a^\varepsilon\sqrt{N_1N_2}}{\theta X}(1+|t_1|)^{2}(1+|t_2|)^{2}(1+|u|)^{14}(1+|v|)^{14},
\end{equation*}
where we have estimated $\sideset{}{^d}\sum_{R_1, R_2}\exp(-c_1\sqrt{\log (R_{1}R_{2})})=\sum_{h_1, h_2\geq0}\exp(-c_1\sqrt{\log 2}\sqrt{h_1+h_2})=\sum_{h\geq0}(h+1)\exp(-c_1\sqrt{\log 2}\sqrt{h})\ll 1$. This completes the proof of Lemma \ref{lem.TN1N2}.
\end{proof}
We now give an upper bound for the off-diagonal term. Proceeding as in Section \ref{Section 1.1}, we split \eqref{eq.3.17} into four parts, and by Lemma \ref{lem.TN1N2}, we have that the contribution from the region $N_1\leq X, N_2\leq X$ is bounded by
\begin{equation*}
\begin{aligned}
&\sideset{}{^d}\sum_{N_1\leq X}\; \sideset{}{^d}\sum_{N_2\leq X} Y(N_1, N_2)^{1+\varepsilon}N_1^{\frac{1}{2}+\frac{1}{2}} N_2^{\frac{1}{2}+\frac{1}{2}} X^{-1}+\sideset{}{^d}\sum_{N_1\leq X} \;\sideset{}{^d}\sum_{N_2\leq X}Y(N_1, N_2)^{1+\varepsilon}N_1^{\frac{1}{2}} N_2^{\frac{1}{2}}\\
&\ll X^{\frac{3}{4}}\sideset{}{^d}\sum_{N_1\leq X} N_1^{\frac{1}{8}}\sqrt{\frac{N_1}{X}}\sideset{}{^d}\sum_{N_2\leq X} N_2^{\frac{1}{8}}\sqrt{\frac{N_2}{X}}
+X^{\frac{3}{4}}\sideset{}{^d}\sum_{N_1\leq X} N_1^{\frac{1}{8}}\sideset{}{^d}\sum_{N_2\leq X} N_2^{\frac{1}{8}}
\ll X.
\end{aligned}
\end{equation*}
The contribution from the region $N_1\leq X, N_2>X$ is bounded by
\begin{equation}\label{eq.3.5}
\begin{aligned}
&\sideset{}{^d}\sum_{N_1\leq X} \;\sideset{}{^d}\sum_{N_2> X} Y(N_1, N_2)^{1+\varepsilon}N_1^{\frac{1}{2}+\frac{1}{2}} N_2^{\frac{1}{2}-1} X^{-\frac{1}{2}+1}
+\sideset{}{^d}\sum_{N_1\leq X}\; \sideset{}{^d}\sum_{N_2> X} Y(N_1, N_2)^{1+\varepsilon}N_1^{\frac{1}{2}} N_2^{\frac{1}{2}-1}X\\
&\ll X^{\frac{3}{8}}\sideset{}{^d}\sum_{N_1\leq X} N_1^{\frac{1}{8}}\sqrt{\frac{N_1}{X}}\sideset{}{^d}\sum_{N_2> X} \sqrt{\frac{X}{N_2}}X^{\frac{1}{2}}
+X^{\frac{3}{8}}\sideset{}{^d}\sum_{N_1\leq X} N_1^{\frac{1}{8}}\sideset{}{^d}\sum_{N_2> X}\sqrt{\frac{X}{N_2}}X^{\frac{1}{2}}
\ll X.
\end{aligned}
\end{equation}
The case $N_1> X, N_2\leq X$ is similar to \eqref{eq.3.5}, so we omit the details. Finally, for $N_1>X, N_2>X$, the contribution is bounded by
\begin{equation*}
\sideset{}{^d}\sum_{N_1> X} \;\sideset{}{^d}\sum_{N_2> X} Y(N_1, N_2)^{1+\varepsilon}N_1^{\frac{1}{2}-1}N_2^{\frac{1}{2}-1}X^2\ll X \sideset{}{^d}\sum_{N_1> X} \sqrt{\frac{X}{N_1}} \sideset{}{^d}\sum_{N_2> X}\sqrt{\frac{X}{N_2}}
\ll X.
\end{equation*}
Consequently, the contribution of the off-diagonal terms is $\ll X$.

Indeed, for squarefree $d$, the case of arbitrary twists follows from the assumption $(d,2q_1q_2)=1$, as shown below.
\begin{equation*}
\sideset{}{^*}\sum_{(d, 2)=1} L\left(\tfrac{1}{2}, f\otimes\chi_{8d}\right)
L\left(\tfrac{1}{2}, g\otimes\chi_{8d}\right)J\left(\tfrac{8d}{X}\right)
=\sideset{}{^*}\sum_{u_0\mid q_1 q_2}\:\sideset{}{^*}\sum_{(d, 2q_1 q_2)=1}L\left(\tfrac{1}{2}, f\otimes\chi_{8u_0d}\right)
L\left(\tfrac{1}{2}, g\otimes\chi_{8u_0d}\right)J\left(\tfrac{8u_0 d}{X}\right)
\end{equation*}
Combined with Proposition \ref{pro. 3.1}, this establishes Theorem \ref{main-thm} and Theorem \ref{second-thm}.
\section{The Proof of Theorem 1.3 and Theorem 1.4}
Let $E_1, E_2$ be non-isogenous elliptic curves over $\BQ$ with conductors $q_1, q_2$. Suppose that there exists a positive square free integer $d_0$ such that both $E_1^{(d_0)}$ and $E_2^{(d_0)}$ have root number $+1$.

We start by introducing our notation, these notations are fixed throughout Section 4. Denote $E_{i, 0}:=E_i^{(d_0)}$ and let $q_i^0$ denote the conductor of $E_{i, 0}$,  $Y=X/d_0$, $Q'=8 d_0\, q_1^0\, q_2^0$.
Let
\begin{equation*}
\mathcal{D}=\{X< d\leq 2X: d \text{ square free},\ w(E_1^{(d)})=w(E_2^{(d)})=1\}.
\end{equation*}
 For a positive fundamental discriminant $h$, if $Y<h\le 2Y$ is square free and $h\equiv1\bmod Q'$, then
\begin{equation*}
 w(E_i^{(d_0h)})=w(E_{i, 0})\chi_h(-q_i^{0})=1, \quad(i=1,2).
\end{equation*}
We thus obtain
\begin{equation*}
\#\mathcal{D} \ge \sideset{}{^*}\sum_{\substack{Y<h\le 2Y\\h\equiv1\bmod Q'}} 1
 =\frac{Y}{Q'}\prod_{p\nmid Q'}(1-p^{-2})+O_{Q'}(\sqrt Y).
\end{equation*}
This proves $\#\mathcal{D}\asymp X$. Let $S$ be the set of primes dividing $2q_1q_2 d_0$, and $p, q$ denote primes. For $i=1, 2$, we set $ \mathcal{P}_i=\left\{p\notin S: 2\mid \#E_i(\BF_p) \right\}, \, T_i(n)=\#\{p\mid n: p\in \mathcal{P}_i\}$, and
\begin{equation*}
\begin{aligned}
\mathcal{D}_i&=\{d\in\mathcal{D}: L(1, E_i^{(d)})\neq 0\}, \: \mathcal{D}_{1, 2}=\{d\in\mathcal{D}: L(1, E_1^{(d)})L(1, E_2^{(d)})\neq 0\},\\
\mathcal{C}_i&=\{d\in\mathcal{D}: L(1, E_i^{(d)})= 0\}.
\end{aligned}
\end{equation*}

We need two auxiliary lemmas before proving the result.

Arango-Pi\~neros--Keliher--Keyes \cite{Arango} generalize Mertens' theorem to Chebotarev sets of prime ideals in Galois extensions of number field. Specifically, we let $G:=\Gal(\BQ(E_i[2])/\BQ)$, $C\subseteq G$ is a conjugacy class, Mertens' theorem implies
\begin{equation}\label{eq.4.5}
\prod_{\substack{p \le x \\ \operatorname{Frob}_p = C}}
\left(1 - \frac{1}{p}\right)
\sim
\left(\frac{e^{-\gamma(\BQ(E_i[2])/\BQ,\ C)}}{\log x}\right)^{\frac{|C|}{|G|}},
\; \text{as } x \to \infty,
\end{equation}
where $p$ runs over all primes of $\BQ$ which are unramified in $\BQ(E_i[2])$, and $\operatorname{Frob}_p$ denote the Frobenius conjugacy class of Frobenius elements at all primes above unramified prime $p$. The constant $e^{-\gamma(\BQ(E_i[2])/\BQ,\ C)}$ can be found in the original reference.

Applying \eqref{eq.4.5} to the relevant Frobenius conjugacy classes, we have
\begin{equation}\label{eq.4.6}
\sum_{p\le z, \ p\in\mathcal{P}_i}\frac{1}{p}=\delta_i\log\log z+O(1),\: \delta_i\ge \tfrac13.
\end{equation}
Let $T_{i,z}(n)=\#\{p\le z:\, p\in\mathcal{P}_i,\, p\mid n\}$ and $z=X^{1/100}$ throughout the rest of the paper. Combining \eqref{eq.4.6} with Chebyshev's inequality, we obtain the following lemma.
\begin{lemma}\label{lem:variance}
Let $\BP$ be a probability measure on positive integers, possibly depending on $X$. For $s=p$ or $pq$, where $p,q\le z$ are distinct and $p, q\notin S$, if the following are satisfied:
\begin{equation}\label{eq:criterion}
 \BP(s\mid n)=\prod_{p\mid s}\rho_p+e_s,\; \rho_p=p^{-1}+O(p^{-2}),\; \sum_{p\leq z,\, p\notin S}|e_p|, \sum_{p, q\leq z,\, p, q\notin S}|e_{pq}|\ll (\log X)^{-2},
\end{equation}
then for $i=1,2$, we have
\begin{equation*}
\BP\left(T_{i,z}(n)< \frac{3}{10}\log\log X \right)\ll \frac{1}{\log\log X}.
\end{equation*}
\end{lemma}

\begin{lemma}\label{lem-1}
For any positive square free $d$ and $i=1, 2$, if $L(1, E_i^{(d)})\ne0$, then we have
\begin{equation}\label{eq.4.1}
L(1, E_i^{(d)})\gg \frac{2^{T_i(d)}}{\sqrt d}.
\end{equation}
\end{lemma}
\begin{proof}
For any positive square free $d$, we let
\begin{equation*}
m=\prod_{p\mid d,\ p\notin S}p,\quad M=(-1)^{(m-1)/2}m, \quad b=d/M=(-1)^{(m-1)/2}\prod_{p\mid d,\ p\in S}p.
\end{equation*}
Let $f_i$ denote the modular form attached to $E_i^{(b)}$. Denote $E_{i, b}:=E_i^{(b)}$ and let $C_i$ denote its conductor, let $P_{f_i}(m):=\Omega_{f_i}$ for $m\equiv1\bmod 4$, $P_{f_i}(m):=i\delta_E\Omega_{f_i}^-$ otherwise. Clearly, $(M,C_i)=1$. Applying Lemma \ref{thm-zhai} to $E_{i, b}$, we obtain
\begin{equation*}
\operatorname{ord}_2\left(\sqrt{M}L(1, E_i^{(d)})/P_{f_i}(m)\right)\geq t_{E_{i, b}}(m)-1, \quad t_{E_{i, b}}(m)=\#\{p\mid m:\ 2\mid\#E_{i, b}(\BF_p)\}.
\end{equation*}
By basic theory of modular symbols, we know that $\sqrt{M}L(1, E_i^{(d)})/P_{f_i}(m)$ is an integer, and by \cite{Lapid} we have the central value is non-negative, thus $L(1, E_i^{(d)})\neq0$ implies
\begin{equation*}
\begin{aligned}
L(1, E_i^{(d)}) \geq \frac{|P_{f_i}(m)|}{\sqrt{m}}2^{t_{E_{i, b}}(m)-1}.
\end{aligned}
\end{equation*}
For $p\mid m$ we have $a_p(E_{i, b})=\pm a_p(E_i)$. This implies that $\#E_{i, b}(\BF_p)\equiv \#E_i(\BF_p)\bmod 2$, so $t_{E_{i, b}}(m)=T_i(d)$. By the definition of $b$, the periods of $f_i$ are depending only on $2q_1q_2d_0$, $f$, $g$. For the finitely many $d$ such that $m=1$, the central values $L(1, E_i^{(d)})$ are constants depending only on $2q_1q_2d_0$. Hence \eqref{eq.4.1} holds.
\end{proof}

\begin{proof}[Proof of Theorem \ref{Fourth-thm}]
Unconditionally, for sufficiently large $X$, it follows immediately from Lemma \ref{lem-1} that
\begin{equation*}
\sideset{}{^*}\sum_{X< d\le 2X} L\left(1, E_1^{(d)}\right)L\left(1, E_2^{(d)}\right)\gg \frac{1}{X}\#\{X< d\le 2X: d \text{ square free},\ L(1, E_1^{(d)})L(1, E_2^{(d)})\neq 0\}.
\end{equation*}
The square free integers $d$ are equidistributed in $(X, 2X]$. For $s=1, p, pq$, with $p, q\leq z$ distinct and $p, q\notin S$, it is easy to see that
\begin{equation*}
\sideset{}{^*}\sum_{\substack{X<d\le2X\\s\mid d}} 1=\frac Xs \zeta(2)^{-1}\prod_{p\mid s}\left(1+\frac 1p\right)^{-1}+O\bigl(\sqrt{X/s}\bigr).
\end{equation*}
It follows that $\rho_p=1/(p+1)$ and $\sum_s|e_s|\ll z^2X^{-1/2}$. By Lemma \ref{lem:variance}, we conclude that there are at most $O(X/\log\log X)$ integers $d$ such that the inequality \(T_i(d)\ge 3\log\log X /10\) fails.

Under Goldfeld's conjecture, we have
\begin{equation*}
0\leq \#\mathcal{D}-\#\mathcal{D}_{1, 2}\leq \#\mathcal{C}_1+\#\mathcal{C}_2=o(X),
\end{equation*}
so $\#\mathcal{D}_{1, 2}\gg X$. From Lemma \ref{lem:variance} and Lemma \ref{lem-1}, it follows that
\begin{equation*}
\sum_{d\in \mathcal{D}}L(1, E_1^{(d)})L(1, E_2^{(d)})\gg \frac{1}{X}\sum_{d\in \mathcal{D}_{1, 2}} 2^{T_1(d)+ T_2(d)}\gg 2^{\frac{3}{5}\log\log X}\gg (\log X)^{\frac{2}{5}}.
\end{equation*}
This completes the proof.
\end{proof}

\begin{proof}[Proof of Theorem \ref{Third-thm}]
We begin by defining some sets. Let $S' := \{ p\in S : p\nmid \operatorname{lcm}(8,q_1^0)\}$,
\begin{equation*}
\begin{aligned}
\mathcal{B}_0 &:= \big\{ Y < h \le 2Y : h \text{ square free},\ h\equiv 1 \bmod{\lcm(8,q_1^0)} \big\},\\
\mathcal{B} &:= \big\{ h\in \mathcal{B}_0 : \chi_{h}(p)=1 \text{ for all } p\in S' \big\}.
\end{aligned}
\end{equation*}

Note that for any $h\in \mathcal{B}$, we have $\chi_h(-q_i^0)=1$ for $i=1, 2$, so $w(E_{i,0}^{(h)})=1$. Apply the result of Radziwi{\l}{\l} and Soundararajan\cite[Proposition 2]{RS} to $E_{1, 0}$, we deduce that there exists smooth function $\Psi(x): (0, \infty)\rightarrow\mathbb{R}_{\geq 0}$ is compactly supported in $(1, 2]$ with $0\le \Psi\le 1$, such that
\begin{equation*}
\sum_{h\in\mathcal{B}} L(1, E_{1,0}^{(h)})\,\Psi\left(h/Y\right)=cY+O(Y^{7/8+\varepsilon})
\end{equation*}
where $c$ is a constant depending on $d_0, E_1, E_2$. 
For $s=p$ or $pq$, again by \cite[Proposition 2, Section 10.2]{RS}, we have
\begin{equation*}
\sum_{h\in\mathcal{B}, \,s\mid h} L(1, E_{1,0}^{(h)})\,\Psi\left(h/Y\right)=cY\prod_{p\mid s}\rho_p+O(Y^{7/8+\varepsilon}s^{3/4}),
\end{equation*}
and satisfies $\rho_p=1/p+O(1/p^2)$. With the following probability measure, 
\begin{equation*}
\BP=\frac{\mathbf 1(h\in\mathcal{B})L(1, E_{1,0}^{(h)})\,\Psi\left(h/Y\right)}{\sum_{h\in\mathcal{B}}L(1, E_{1,0}^{(h)})\,\Psi\left(h/Y\right)},
\end{equation*}
we have
\begin{equation*}
\BP(s\mid h)=\prod_{p\mid s}\rho_p+O(Y^{-1/8+\varepsilon}s^{3/4}).
\end{equation*}
This verifies the hypotheses of Lemma \ref{lem:variance}, as $T_2(h)=T_2(d_0 h)$, hence
\begin{equation}\label{eq.4.2}
\sum_{\substack{h\in\mathcal{B} \\ T_2(d_0 h)\geq \frac{3}{10}\log\log X}} L(1, E_{1,0}^{(h)})\,\Psi\left(h/Y\right) \gg X.
\end{equation}

From Li's\cite{Li} result for the second moment, it follows that
\[
\sum_{h\in \mathcal{B}} L(1, E_{1,0}^{(h)})^2 \, \Psi\left(h/Y\right)\ll Y\log Y.
\]
We let $\mathbf 1(L(1, E_{2,0}^{(h)})=0)=1$ when $L(1, E_{2,0}^{(h)})=0$, and $0$ otherwise. By Cauchy--Schwarz, we have
\begin{equation}\label{eq.4.7}
\begin{aligned}
\sum_{h\in \mathcal{B},\ L(1, E_{2,0}^{(h)})=0} L(1, E_{1,0}^{(h)})\,\Psi\left(h/Y\right)
&= \sum_{h\in \mathcal{B}} L(1, E_{1,0}^{(h)})\, \mathbf 1(L(1, E_{2,0}^{(h)})=0)\, \Psi\left(h/Y\right) \\
&\le \big(\sum_{h\in \mathcal{B}} L(1, E_{1,0}^{(h)})^2 \, \Psi\left(h/Y\right)\big)^{\frac12}
\big(\sum_{h\in \mathcal{B},\, L(1, E_{2,0}^{(h)})=0}1 \big)^{\frac12} \\
&\ll \sqrt{\#\mathcal{C}_2 X\log X}.
\end{aligned}
\end{equation}
We let $\mathcal{G}=\left\{h\in \mathcal{B}: T_2(d_0 h) \ge \frac{3}{10}\log\log X,\ L(1, E_{2,0}^{(h)})\neq 0 \right\}$. Under Sarnak's conjecture and \eqref{eq.4.2}, \eqref{eq.4.7}, we see that
\begin{equation}\label{eq.4.4}
\begin{aligned}
&\quad\sum_{h\in \mathcal{G}} L(1, E_{1,0}^{(h)})\,\Psi\left(h/Y\right)\\
&=\sum_{\substack{h\in \mathcal{B} \\  T_2(d_0 h) \ge \frac{3}{10}\log\log X}} L(1, E_{1,0}^{(h)})\,\Psi\left(h/Y\right)
-\sum_{\substack{h\in \mathcal{B} \\ T_2(d_0 h) \ge \frac{3}{10}\log\log X \\ L(1, E_{2,0}^{(h)})=0}} L(1, E_{1,0}^{(h)})\,\Psi\left(h/Y\right)\\
&\gg X-X^{\frac{7}{8}+o(1)}(\log X)^{\frac{1}{2}}.
\end{aligned}
\end{equation}
Moreover, from Lemma \ref{lem-1}, for all $h\in \mathcal{G}$, we have the following lower bound
\begin{equation}\label{eq.4.3}
L(1, E_{2,0}^{(h)}) \gg \frac{2^{T_2(d_0h)}}{\sqrt{d_0 h}} \gg X^{-1/2}(\log X)^{\frac15}.
\end{equation}
Therefore, by \eqref{eq.4.4} and \eqref{eq.4.3}, we conclude that
\begin{equation*}
\begin{aligned}
\sum_{d\in \mathcal{D}} L(1, E_{1}^{(d)}) L(1, E_{2}^{(d)})&\gg\sideset{}{^*}\sum_{\substack{Y<h \leq 2Y \\ w(E_{1,0}^{(h)})=w(E_{2,0}^{(h)})=1}} L(1, E_{1,0}^{(h)}) L(1, E_{2,0}^{(h)})\\
& \gg \sum_{h\in \mathcal{G}}L(1, E_{1,0}^{(h)}) L(1, E_{2,0}^{(h)})\, \Psi(h/Y)\gg X^{\frac{1}{2}}(\log X)^{\frac15}.
\end{aligned}
\end{equation*}
We complete the proof.
\end{proof}

\bigskip

\noindent Tong Wei, {\it Research Center for Mathematics and Interdisciplinary Sciences, Shandong University, Qingdao, Shandong, China.}

\smallskip
\noindent {\it E-mail:} 202421344@mail.sdu.edu.cn

\bigskip

\noindent Shuai Zhai, {\it Mathematical Research Center, Shandong University, Jinan, Shandong, China.}

\smallskip
\noindent {\it E-mail:} zhai@sdu.edu.cn

\end{document}